%% file: main20261017.tex
\documentclass[11pt]{amsart}

\usepackage{amsmath,amssymb,amsthm,mathtools, color, comment}
\usepackage[margin=1in]{geometry}
\usepackage{enumitem}
\usepackage{tikz}
\usetikzlibrary{arrows.meta,decorations.markings}

\usepackage[hidelinks]{hyperref}

\newtheorem{theorem}{Theorem}[section]
\newtheorem{proposition}[theorem]{Proposition}
\newtheorem{lemma}[theorem]{Lemma}
\newtheorem{corollary}[theorem]{Corollary}

\theoremstyle{definition}

\newtheorem{example}[theorem]{Example}
\newtheorem{definition}[theorem]{Definition}

\theoremstyle{remark}
\newtheorem{remark}[theorem]{Remark}

\numberwithin{equation}{section}
\newcommand{\Pc}{\mathcal P}
\newcommand{\T}{\mathcal T}
\newcommand{\Lip}{\operatorname{Lip}}

\title{Extremal facet counts for symmetric edge polytopes}
\author{Aki Mori, Kenta Mori and Hidefumi Ohsugi}

\address{Aki Mori,
	Center for Physics and Mathematics, 
    Institute for Liberal Arts and Sciences, 
    Osaka Electro-Communication University, 
    Neyagawa, Osaka 572-8530, Japan} 
\email{a-mori@osakac.ac.jp}

\address{Kenta Mori,
	Department of Mathematical Sciences,
	School of Science,
	Kwansei Gakuin University,
	Sanda, Hyogo 669-1330, Japan}
\email{k-mori@kwansei.ac.jp}

\address{Hidefumi Ohsugi,
	Department of Mathematical Sciences,
	School of Science,
	Kwansei Gakuin University,
	Sanda, Hyogo 669-1330, Japan} 
\email{ohsugi@kwansei.ac.jp}

\subjclass[2020]{Primary 52B05; Secondary 52B20, 05C35.}
\keywords{symmetric edge polytope, facet number, long-hole-free graph, $K_4$-minor-free graph,
Lipschitz polytope, reflexive polytope}
\date{}

\begin{document}

\begin{abstract}
The symmetric edge polytope associated with a connected graph $G$ on $n \ge 2$ vertices is an $(n-1)$-dimensional reflexive polytope. 
Let $F(G)$ denote its number of facets. 
We prove the Braun--Bruegge lower bound
$F(G)\ge
2^{\lfloor n/2\rfloor}+2^{\lceil n/2\rceil}-2$
for every connected graph, with equality if and only if
$G\cong K_{\lfloor n/2\rfloor,\lceil n/2\rceil}$.
For connected graphs whose blocks are each either long-hole-free or
$K_4$-minor-free, we also establish the Braun--Bruegge upper bound
and characterize all equality cases.
In particular,
$F(G)\le 6^{(n-1)/2}$
for every such graph.
\end{abstract}

\maketitle

\input{intro_flow_revised}

\section{The sharp lower bound for all connected graphs}\label{sec:lower}

Let $G$ be a connected graph with at least two vertices.
We use the facet-labeling description of Higashitani,
Jochemko, and Micha{\l}ek~\cite[Theorem~3.1]{HigashitaniJochemkoMichalek2019}.
This characterization was extended to directed edge
polytopes by Numata, Takahashi, and Tamaki
\cite{NumataTakahashiTamaki}.
Related graph-theoretic descriptions of facets and faces
in terms of bipartite facet subgraphs are given
in~\cite{ChenDavisKorchevskaia2023}.
An integer-valued function $f:V(G)\to\mathbb Z$
is called an \emph{integer $1$-Lipschitz labeling} of $G$ if
$|f(x)-f(y)|\le1
$ for any $xy\in E(G)$.
For such a labeling, 
an edge $xy$ is called \emph{tight} if $|f(x)-f(y)|=1
$, and we define the \emph{tight-edge graph} of $f$ by
\[
\T_f=
\bigl(V(G),\{xy\in E(G):|f(x)-f(y)|=1\}\bigr).
\]
The facets of $\Pc_G$ are represented, modulo addition of a constant, by the integer
$1$-Lipschitz labelings $f$ for which $\T_f$ is connected.
We call these \emph{facet labelings}.

Let $G$ be a connected graph on $n$ vertices.
Given a subset $A\subseteq V(G)$, let
\[
\delta(A):=\{uv\in E(G):|\{u,v\}\cap A|=1\}
\]
denote the \textit{cut} determined by $A$.
For example, $\delta(\emptyset)=\delta(V(G))=\emptyset$.
Note that $\delta(A)=\delta(V(G)\setminus A)$.
Moreover, since $G$ is connected, these are the only two subsets of
$V(G)$ that determine the same cut. Hence $G$ has exactly $2^{n-1}$
cuts, including the empty cut.

Let $\mathcal M(G)$ denote the cuts that are maximal
under inclusion, not necessarily of maximum cardinality.
Write $c(H)$ for the number of connected components of a graph $H$.

\begin{lemma}\label{lem:cut-cover}
Let $G$ be a connected graph on $n\ge2$ vertices
with $\mathcal M(G)=\{\delta(A_1),\dots,\delta(A_s)\}$.
For each $i=1,\dots,s$, let
$B_i=V(G)\setminus A_i$, $a_i=c(G[A_i])$, $b_i=c(G[B_i])$, and $m_i=a_i+b_i$.
Then, for each $i=1,\dots,s$, the graph
$(V(G),\delta(A_i))$ is connected and $2\le m_i\le n$. Moreover,
\begin{equation}\label{eq:cut-cover}
 \sum_{i=1}^s (2^{m_i-1}-1)\ge 2^{n-1}-1.
\end{equation}
\end{lemma}

\begin{proof}
Fix $i\in\{1,\dots,s\}$.
The spanning subgraph
$M_i:=(V(G),\delta(A_i))$
is bipartite. 
Moreover, it is edge-maximal among bipartite spanning subgraphs of $G$. 
Indeed, if a subgraph $M$ with \(M_i\subsetneq M\subseteq G\) were bipartite, then a
bipartition of \(M\) would determine a cut properly containing
\(\delta(A_i)\), contrary to \(\delta(A_i)\in\mathcal M(G)\).

We claim that $M_i$ is connected. Otherwise, since $G$ is connected,
there is an edge of $G$ joining two distinct components of $M_i$.
By interchanging the two color classes in one of these components if
necessary, this edge can be added to $M_i$ while preserving
bipartiteness, contradicting the maximality of $M_i$.
Therefore $M_i$ is connected.
In particular,
$A_i \ne \emptyset$, $B_i\ne \emptyset$, and hence $2\le m_i\le n$.

A cut $C=\delta(D)$ is contained in $\delta(A_i)$ if and only if
no edge of $G-\delta(A_i)$ has one endpoint in $D$ and the other in
$V(G)\setminus D$. Equivalently, for every connected component $H$ of
$G-\delta(A_i)$, either $V(H)\subseteq D$ or
$V(H)\subseteq V(G)\setminus D$.
Thus $D$ is obtained by choosing some of the $m_i$ connected components
of $G-\delta(A_i)$ and taking the union of their vertex sets.
Since $D$ and $V(G)\setminus D$ define the same cut, complementary
choices of components give the same cut. Hence there are exactly
$2^{m_i-1}$ cuts contained in $\delta(A_i)$, including the empty cut.
There are no further identifications, since in a connected graph two
vertex sets define the same cut only when they are equal or complementary.

Every cut is contained in an inclusion-maximal cut, since the set
of cuts is finite. Therefore, counting the nonempty cuts contained in
$\delta(A_1),\dots,\delta(A_s)$, with repetitions allowed, gives
\[
2^{n-1}-1
\le
\sum_{i=1}^s \bigl(2^{m_i-1}-1\bigr),
\]
which proves~\eqref{eq:cut-cover}.
\end{proof}

\begin{lemma}\label{lem:cut-facet-families}
With the notation of Lemma~\ref{lem:cut-cover}, we have
\begin{equation}\label{eq:cut-facet-families}
F(G)\ge\sum_{i=1}^s (2^{a_i}+2^{b_i}-2).
\end{equation}
\end{lemma}

\begin{proof}
Fix $i\in\{1,\dots,s\}$.
Set all labels on $B_i$ equal to zero, and independently assign either
$1$ or $-1$ to each connected component of $G[A_i]$.
Every edge in $\delta(A_i)$ is tight, while every edge of
$G[A_i]$ or $G[B_i]$ has equal endpoint labels.
By Lemma~\ref{lem:cut-cover}, the graph $(V(G),\delta(A_i))$ is connected,
so these labelings give $2^{a_i}$ distinct
facet labelings modulo constants.
Interchanging $A_i$ and $B_i$ gives another $2^{b_i}$ facet labelings.

The two families have exactly two common classes modulo constants.
Indeed, suppose that a labeling from the first family and a labeling
from the second family differ by a constant.
Since the first labeling is zero on $B_i$, while the second is constant
on each connected component of $G[B_i]$ with values in $\{1,-1\}$,
the second labeling must be constant on all of $B_i$.
Similarly, the first labeling must be constant on all of $A_i$.
The two constants have opposite signs, and both choices of sign occur.
Hence the union of the two families has size
$2^{a_i}+2^{b_i}-2$.

Every labeling in this union has tight-edge set exactly
$\delta(A_i)$. Therefore the families arising from distinct cuts
$\delta(A_1),\dots,\delta(A_s)$ are disjoint.
Summing over $i=1,\dots,s$ proves~\eqref{eq:cut-facet-families}.
\end{proof}

\begin{lemma}\label{lem:lower-ratio}
For $m\ge2$, let $L_m:=2^{\lfloor m/2\rfloor}+2^{\lceil m/2\rceil}-2$ and set
\[
 \rho_m=\frac{L_m}{2^{m-1}-1}.
\]
Then $\rho_m$ is strictly decreasing. Moreover, for positive integers
$a,b$ with $a+b=m\le n$,
\begin{equation*}
 2^a+2^b-2\ge L_m\ge\rho_n(2^{m-1}-1),
\end{equation*}
and the second inequality is strict if $m<n$.
\end{lemma}

\begin{proof}
For fixed $a+b=m$, the quantity $2^a+2^b$ is minimized when
$a$ and $b$ differ by at most $1$. 
Hence $2^a+2^b \ge 2^{\lfloor m/2\rfloor}+2^{\lceil m/2\rceil}$.
Directly from the definition, $L_{m+1}\le2L_m$ for $m\ge2$.
Consequently,
\[
 \rho_{m+1}
 \le
 \frac{2L_m}{2(2^{m-1}-1)+1}
 =
 \frac{L_m}{(2^{m-1}-1)+\frac{1}{2}}
 <\frac{L_m}{2^{m-1}-1}=\rho_m.
\]
This proves all remaining assertions.
\end{proof}


\begin{proof}[Proof of the lower-bound part of Theorem~\ref{thm:intro-main}]
Write $\mathcal M(G)=\{\delta(A_1),\ldots,\delta(A_s)\}$
and use the notation $a_i,b_i,m_i$ of Lemma~\ref{lem:cut-cover}.
Lemmas~\ref{lem:cut-cover}--\ref{lem:lower-ratio} give
\begin{align} \label{daiji}
 F(G)
 \ge\sum_{i=1}^s(2^{a_i}+2^{b_i}-2)
 \ge\rho_n\sum_{i=1}^s(2^{m_i-1}-1)
 \ge\rho_n(2^{n-1}-1)=L_n.
\end{align}

If $G$ is nonbipartite, then $\delta(A_i)\ne E(G)$ for every
$i\in\{1,\dots,s\}$. 
Thus $G-\delta(A_i)$ has at least one edge,
and hence $m_i\le n-1$ for every $i$. 
By Lemma~\ref{lem:lower-ratio}, the
second inequality in \eqref{daiji} is strict.
Therefore we have $F(G) > L_n$.

It remains to characterize equality in the bipartite case.
By
\cite[Proposition~2.8]{MoriMoriOhsugi2025}, every connected bipartite
graph $G$ on $n$ vertices satisfies $F(G)\ge L_n$, with equality if
and only if $G\cong K_{\lfloor n/2\rfloor,\lceil n/2\rceil}$.
This completes the proof.
\end{proof}

\section{Preparations for the upper bounds}\label{sec:prelim}

Recall that $F(G)$ is the number of facets of the symmetric edge polytope $\mathcal P_G$ of a connected graph $G$ with 
at least two vertices. 
However, graphs with one vertex may occur after contraction.
For such graphs,
we use the extended counting convention
$F(K_1)=1$.


For a polytope $P$, let $\operatorname{Vert}(P)$
denote its vertex set and let
$f_0(P):=|\operatorname{Vert}(P)|$.
We set $f_0(\emptyset)=0$.
For an edge $e=xy$ of a graph $H$, the graph $H/e$ (also written $H/xy$)
is obtained by identifying $x$ and $y$, deleting loops, and replacing
parallel edges by a single edge. More generally, for a nonempty vertex
set $C$ inducing a connected subgraph, $H/C$ denotes the simple graph
obtained by identifying all vertices of $C$ to a single vertex.
It can equivalently be obtained by contracting a spanning tree of $H[C]$.
The \emph{blocks} of a connected graph with at least two vertices
are its maximal $2$-connected subgraphs and its bridges, each bridge
being regarded as a copy of $K_2$.

\subsection{The Lipschitz viewpoint}

In this subsection, let $G$ be connected with at least two vertices,
and let $d_G$ denote its shortest-path distance. The
Kantorovich--Rubinstein polytope of this finite metric space is
\[
 \operatorname{KR}(G)
 =\operatorname{conv}\left\{
   \frac{e_x-e_y}{d_G(x,y)}: x,y \in V(G),\; x\ne y
  \right\}.
\]
By \cite[Theorem~6]{DaliDelucchiMichalek2022},
the symmetric edge polytope $\mathcal P_G$ coincides with the
Kantorovich--Rubinstein polytope of the shortest-path metric on $V(G)$. 
Indeed, every edge vector
$e_x-e_y$ occurs in $\operatorname{KR}(G)$ because $d_G(x,y)=1$.  In the
other direction, if
$x=v_0,v_1,\ldots,v_k=y$ is a shortest path, then
\[
 \frac{e_x-e_y}{d_G(x,y)}
 =\frac1k\sum_{r=0}^{k-1}(e_{v_r}-e_{v_{r+1}}),
\]
and hence every point in the defining set of $\operatorname{KR}(G)$ belongs to $\Pc_G$.
For finite metric spaces, the Kantorovich--Rubinstein polytope
is polar dual to the corresponding Lipschitz polytope.
See \cite{GordonPetrov2017, Vershik2015}.  
Let $\mathbf1 = (1,\dots,1)$.
Viewing $\mathcal P_G$ as a full-dimensional polytope in the hyperplane
$\sum_v x_v=0$, and identifying the dual of this hyperplane with
$\mathbb R^{V(G)}/\mathbb R\mathbf1$, its polar is
\begin{equation}
 \Lip(G):=
 \left\{[f]\in\mathbb R^{V(G)}/\mathbb R\mathbf1:
 |f(x)-f(y)|\le1\text{ for every }xy\in E(G)\right\}.
 \label{eq:LipG}
\end{equation}
Here $[f]$ denotes the class of $f$ modulo constants, that is, $[f]=\{f+r\mathbf 1:r\in\mathbb R\}$.
Indeed, since $\langle f,e_u-e_v\rangle=f(u)-f(v)$,
the polar inequalities for the vertices
$\pm(e_u-e_v)$ are exactly
$
|f(u)-f(v)|\le1
$
for
$
uv\in E(G).
$
Since $\mathcal P_G$ lies in the hyperplane
$\sum_{v\in V(G)}x_v=0$, the dual is naturally identified modulo
constant functions.
We call 
\[|f(u)-f(v)|\le1\]
the \textit{edge inequality} associated with $uv\in E(G)$.
The edge inequalities imply
$|f(x)-f(y)|\le d_G(x,y)$ for all vertices $x,y$, 
and hence \eqref{eq:LipG}
is precisely the unit ball of real-valued $1$-Lipschitz functions on the
graph metric, modulo constants.  
Since polarity exchanges facets and
vertices, we have
\begin{align}  \label{f_to_v}
 F(G)=f_0(\Lip(G)).
\end{align}
Thus one may regard the Braun--Bruegge problem as a vertex problem for $\Lip(G)$.
If $G=K_1$, then there are no edge constraints, and all labelings differ by an additive constant. 
Hence $\Lip(K_1)=\mathbb R/\mathbb R=\{0\}$ and 
$ f_0(\Lip(K_1))=1$.
Thus \eqref{f_to_v} holds even for $G=K_1$ in our convention.

By polarity, the facet labelings recalled in Section~\ref{sec:lower}
also represent the vertices of $\Lip(G)$.

We will use 1-sum multiplicativity
\cite[Proposition~9]{BraunBruegge2023}.

\begin{proposition}\label{lem:onesum}
Let $G=G_1\cup G_2$ with
$V(G_1)\cap V(G_2)=\{v\}$, where $G_1$ and $G_2$ are connected.
Then $ F(G)
 =
 F(G_1)F(G_2)$.
\end{proposition}

The following, except for (i), was noted by Braun and
Bruegge~\cite[Conjecture~2]{BraunBruegge2023}.
All the assertions follow from Proposition~\ref{lem:onesum},
the definition of $W_d$, and the equalities
$F(K_2)=2$, $F(K_3)=6$, and $F(K_4)=14$.

\begin{proposition}\label{prop:attainment}
The following graphs $G$ satisfy $F(G)=W_{|V(G)|-1}${\rm :}
\begin{enumerate}[label={\rm (\roman*)}]
\item $G=K_2$;
\item a $1$-sum of triangles;
\item a $1$-sum of one copy of $K_4$ and zero or more triangles.
\end{enumerate}
\end{proposition}

\begin{lemma}\label{lem:Wsuper}
For all nonnegative integers $a$ and $b$, we have $W_aW_b\le W_{a+b}.$
If $a,b>0$, equality holds if and only if $a,b\ge 2$ and at least one of $a,b$ is even.
Moreover, for every $d\ge 0$,
\[
2^d\le W_d,\qquad 2W_d\le W_{d+1},\qquad 6W_d\le W_{d+2},
\]
where the first inequality is strict for $d\ge 2$. Finally, $8W_d+W_{d+2}\le W_{d+3},$
with equality if and only if $d$ is even.
\end{lemma}

\begin{proof}
The assertion $W_aW_b\le W_{a+b}$ is immediate if $a=0$ or $b=0$
since $W_0=1$.
Assume that $a,b\ge1$.
If $a=b=1$, then $W_aW_b=4 < 6 = W_{a+b}$.
If $a \ge 2$ and $b=1$, 
we have
\[
 \frac{W_aW_1}{W_{a+1}}
 =
  \frac{2 W_a}{W_{a+1}}
 =
 \begin{cases}
  6/7, & a \text{ even},\\[2mm]
  7/9, & a \text{ odd}.
 \end{cases}
\]
Thus $W_aW_1<W_{a+1}$.
We may therefore assume that $a,b\ge2$.
If $a$ is even, then
\[
 W_aW_b
 =
  \begin{cases}
 6^{a/2}6^{b/2}
 =6^{(a+b)/2}
 =W_{a+b}, & b \text{ even},\\[2mm]
6^{a/2}\cdot 14\cdot 6^{(b-3)/2}
 =14 \cdot 6^{(a+b-3)/2}
 =W_{a+b}, & b \text{ odd}.
 \end{cases}
\]
If $a$ and $b$ are both odd, then
\[
 W_aW_b
 =14^2  \cdot 6^{(a+b-6)/2}
 < 6^{(a+b)/2}
 =W_{a+b},
\]
since $14^2 < 6^3$.
Thus $W_aW_b\le W_{a+b}$ in all cases.

Taking \((a,b)=(1,d)\) and \((2,d)\)
gives 
$
2W_d\le W_{d+1}
$
and
$
6W_d\le W_{d+2},
$
respectively.
The comparisons above also give the stated equality conditions.
The inequality $2^d\le W_d$, with strict inequality for $d\ge2$,
follows directly from the definition of $W_d$.

Finally, if $d$ is even, then $8W_d+W_{d+2}=14W_d=W_{d+3}$.
For $d=1$, we have $8W_1+W_3=30<36=W_4$. 
If $d\ge3$ is odd,
then
\[
8W_d+W_{d+2}=14W_d
<
\frac{108}{7}W_d
=
\frac{6^3}{14}W_d
=
W_{d+3}.
\]
This also gives the stated equality condition.
\end{proof}

We also use the following known bipartite bound
\cite[Lemma~32 and Corollary~33]{DaliDelucchiMichalek2022}.

\begin{proposition}\label{prop:bipartite-known}
Let $G$ be a connected bipartite graph with at least two
vertices.
Every edge of $G$ is tight in every facet labeling of $G$,
and $F(G)\le2^{|V(G)|-1}$.
\end{proposition}

\subsection{Two-terminal profiles and gluing}\label{subsec:two-terminal-profiles}

For a specified nonempty boundary $T\subseteq V(H)$, a
\emph{boundary-rooted labeling} of a connected graph $H$ is an integer
$1$-Lipschitz labeling $f$ such that every connected component of
$\T_f$ meets $T$. Such labelings are counted modulo addition of a
constant.

\begin{lemma}\label{lem:boundary-contraction}
Let $H$ be connected, and let $T\subseteq V(H)$ be nonempty with
$H[T]$ connected. The number of boundary-rooted labeling classes of
$H$ that are constant on $T$ is $F(H/T)$.
\end{lemma}

\begin{proof}
Let $\pi:V(H)\to V(H/T)$ be the quotient map.
A labeling $f$ constant on $T$ corresponds uniquely to a labeling $g$
of $H/T$ through
\[
 f(v)=g(\pi(v))\qquad(v\in V(H)).
\]
For every edge $uv\in E(H)$, we have
$|f(u)-f(v)|=|g(\pi(u))-g(\pi(v))|$.
Thus this correspondence preserves the edge inequalities and induces
a bijection modulo addition of constants.

The tight graph $\T_g$ is obtained from $\T_f$ by identifying $T$.
If every component of $\T_f$ meets $T$, this identification joins
all components. If a component is disjoint from $T$, it remains
separate after the identification. Hence
\[
 \T_g\text{ is connected}
 \quad\Longleftrightarrow\quad
 K\cap T\ne\emptyset
 \text{ for every connected component }K\text{ of }\T_f.
\]
The condition on the right is precisely that $f$ is boundary-rooted.
When $H/T$ has at least two vertices, the facet-labeling criterion
therefore gives exactly $F(H/T)$ such classes.

If $H/T=K_1$, then $T=V(H)$ and the only class constant on $T$ is
the constant class. It is boundary-rooted and is counted by
$F(K_1)=1$.
\end{proof}

\begin{figure}[htbp]
\centering
\begin{tikzpicture}[
  vertex/.style={
    circle,draw,fill=white,inner sep=0pt,minimum size=5pt
  },
  tight/.style={line width=1.2pt},
  nontight/.style={densely dashed},
  every node/.style={font=\small}
]
\begin{scope}
  \filldraw[fill=gray!15,draw=gray!60]
    (1.8,0) ellipse [x radius=1.0cm,y radius=0.5cm];

  \draw[tight] (0,0) -- (1.2,0);
  \draw[nontight] (1.2,0) -- (2.4,0);
  \draw[tight] (2.4,0) -- (3.6,0);

  \node[vertex,label=above:$1$,label=below:$x$] at (0,0) {};
  \node[vertex,label=above:$0$,label=below:$a$] at (1.2,0) {};
  \node[vertex,label=above:$0$,label=below:$b$] at (2.4,0) {};
  \node[vertex,label=above:$1$,label=below:$y$] at (3.6,0) {};

  \node at (1.8,-0.8) {$T=\{a,b\}$};
  \node at (1.8,0.9) {$H,\ f$};
\end{scope}

\draw[->,thick] (4.1,0) -- (5.5,0)
  node[midway,above] {contract $T$};

\begin{scope}[xshift=6cm]
  \draw[tight] (0,0) -- (1.2,0) -- (2.4,0);

  \node[vertex,label=above:$1$,label=below:$x$] at (0,0) {};
  \node[vertex,label=above:$0$,label=below:$q$] at (1.2,0) {};
  \node[vertex,label=above:$1$,label=below:$y$] at (2.4,0) {};

  \node at (1.2,-0.8) {$\pi(T)=\{q\}$};
  \node at (1.2,0.9) {$H/T,\ g$};
\end{scope}
\end{tikzpicture}
\caption{Boundary contraction.}
\label{fig:boundary-contraction}
\end{figure}
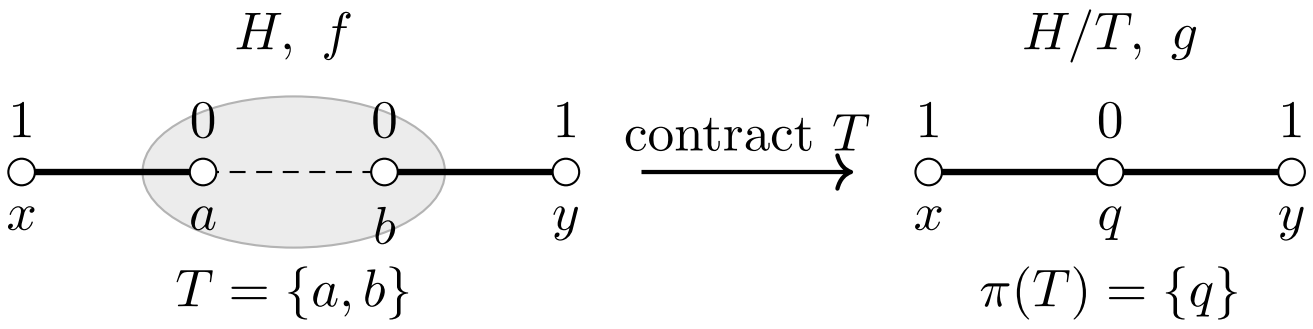

Figure~\ref{fig:boundary-contraction} illustrates
the boundary contraction in Lemma~\ref{lem:boundary-contraction}.
The numbers above the vertices are labeling values.
Thick solid edges are tight, and the dashed edge is nontight.
The labeling $f$ is constant on the shaded set $T$.
Each component of $\T_f$ meets $T$, so identifying $T$
makes the quotient tight graph $\T_g$ connected.

A \textit{two-terminal graph} is a connected graph $H$ with two distinct
specified vertices $x,y$. 
For $t\in\mathbb Z$, define
\begin{align*}  
C_H(t)
&:=
\#\left\{
f:V(H)\to\mathbb Z:
\begin{array}{l}
f(x)=0,\ f(y)=t,\\
|f(u)-f(v)|\le1\quad(uv\in E(H)),\\
\T_f\text{ is connected}
\end{array}
\right\},\\
S_H(t)
&:=
\#\left\{
f:V(H)\to\mathbb Z:
\begin{array}{l}
f(x)=0,\ f(y)=t,\\
|f(u)-f(v)|\le1\quad(uv\in E(H)),\\
\T_f\text{ has exactly two connected components,}\\
x\text{ and }y\text{ lie in different components}
\end{array}
\right\}.
\end{align*}
Although the terminals $x$ and $y$ are not displayed in the notation, $C_H$ and $S_H$ depend on the chosen ordered pair $(x,y)$.
Both sequences have finite support, and the
facet-labeling criterion from Section~\ref{sec:lower} gives
\begin{equation}\label{eq:kfour-total}
 F(H)=\sum_{t\in\mathbb Z}C_H(t).
\end{equation}
Let $U_H=(C_H,S_H)$. 
We call $U_H$ the \emph{profile} of $H$.

Let $A$ and $B$ be two-terminal graphs whose vertex sets are disjoint
before the prescribed terminal identifications. 
Their \textit{series composition} $A\circ B$
is obtained by identifying the second terminal of $A$ with the first
terminal of $B$. 
Their \textit{parallel composition} $A\parallel B$ is obtained by identifying
the first terminals with each other and the second terminals with each
other.
A \emph{two-terminal
series-parallel graph} is obtained from single edges by these
operations. 
If parallel composition creates multiple edges between the terminals, we keep only one of them, since all such edges impose the same constraint 
$|f(x)-f(y)|\le1$.
In Figure~\ref{fig:bb-profile-composition}, shaded regions indicate
tight components, and solid segments represent tight paths with
internal vertices suppressed. Parenthesized quantities are the
terminal differences of the factors.
In the series diagrams, $z$ denotes the identified terminal
and $k=f(z)$, where $f(x)=0$ and $f(y)=t$.
\input{fig_profile_composition.tex}

More generally, a profile is a pair $U=(c_U,s_U)$
of finitely supported functions
$c_U,s_U:\mathbb Z\to\mathbb R_{\ge0}$.
For a pair of profiles
$U=(c_U,s_U)$ and $V=(c_V,s_V)$, define
\begin{equation}\label{eq:kfour-operations}
\begin{aligned}
 \Sigma(U,V)
 &=
 \bigl(c_U*c_V,\,
 s_U*c_V+c_U*s_V\bigr),\\
 \Pi(U,V)
 &=
 \bigl(c_U\odot c_V+c_U\odot s_V+s_U\odot c_V,\,
 s_U\odot s_V\bigr),
\end{aligned}
\end{equation}
where $*$ denotes convolution
\[(a*b)(r)=\sum_{k\in\mathbb Z}a(k)b(r-k) \qquad (r\in\mathbb Z),\]
and $\odot$ denotes coefficientwise
multiplication
\[(a\odot b)(r)=a(r)b(r)  \qquad (r\in\mathbb Z).\]

\begin{lemma}\label{lem:kfour-composition}
The profiles satisfy
$U_{A_1\circ A_2}=\Sigma(U_{A_1},U_{A_2})$ and
$U_{A_1\parallel A_2}=\Pi(U_{A_1},U_{A_2})$.
\end{lemma}

\begin{proof}
Fix $t\in\mathbb Z$.
Let $H=A_1\circ A_2$ or $H=A_1\parallel A_2$, and let $x,y$
be its terminals. Let $f$ be a labeling counted by
$C_H(t)$ or $S_H(t)$, so that $f(x)=0$ and $f(y)=t$.
For $i=1,2$, write $x_i,y_i$ for the terminals of $A_i$ and put
\[
 g_i(w):=f(w)-f(x_i)\quad(w\in V(A_i)),\qquad
 t_i:=f(y_i)-f(x_i).
\]
Then $g_i(x_i)=0$, $g_i(y_i)=t_i$, and
\[
 |g_i(u)-g_i(v)|=|f(u)-f(v)|\le1\quad(uv\in E(A_i)),
 \qquad E(\T_{g_i})=E(\T_f)\cap E(A_i).
\]
Every tight component of $g_i$ must meet $\{x_i,y_i\}$.
Indeed, a component disjoint from these terminals has no tight edge
to the rest of $A_i$, and only the terminals of $A_i$ are identified
with vertices of the other factor. It would therefore remain a
component of $\T_f$ containing neither terminal of $H$, contrary
to the definition of $C_H$ or $S_H$.
Thus $\T_{g_i}$ is either connected or has exactly two components,
one containing each terminal. Hence $g_i$ is counted by
$C_{A_i}(t_i)$ or $S_{A_i}(t_i)$, respectively.
Conversely, compatible normalized labelings of the two factors glue
uniquely after adding the constant required by the terminal
identifications, as described below.

First suppose that $H=A_1\circ A_2$ is a series composition, and let
$z=y_1=x_2$ be the identified terminal.
Here $x=x_1$ and $y=y_2$. Put $k=f(z)$.
Then the terminal differences on $A_1$ and $A_2$ are
\[
 t_1=f(z)-f(x)=k,\qquad
 t_2=f(y)-f(z)=t-k.
\]
The union of the two tight graphs is connected exactly
in state $(C,C)$, while it has two terminal-separating components
exactly in states $(S,C)$ and $(C,S)$. Thus
\begin{align*}
     C_H(t)
 &=\sum_{k\in\mathbb Z} C_{A_1}(k)C_{A_2}(t-k),\\
 S_H(t)
 &=\sum_{k\in\mathbb Z}
 \bigl(
   S_{A_1}(k)C_{A_2}(t-k)+C_{A_1}(k)S_{A_2}(t-k)
 \bigr).
\end{align*}
The state $(S,S)$ gives three tight components and hence contributes
to neither term. This gives $U_H=\Sigma(U_{A_1},U_{A_2})$.

Now suppose that $H=A_1\parallel A_2$ is a parallel composition.
Here $x=x_1=x_2$ and $y=y_1=y_2$, so the restrictions
$f|_{V(A_1)}$ and $f|_{V(A_2)}$ both have terminal difference $t$.
The union of their tight graphs is connected in states
$(C,C)$, $(C,S)$, and $(S,C)$, and has two terminal-separating
components in state $(S,S)$. Hence
\begin{align*}   
 C_H(t)
 &=
 C_{A_1}(t)C_{A_2}(t)
 +C_{A_1}(t)S_{A_2}(t)
 +S_{A_1}(t)C_{A_2}(t),\\
 S_H(t)&=S_{A_1}(t)S_{A_2}(t).
\end{align*}
Thus $U_H=\Pi(U_{A_1},U_{A_2})$.
\end{proof}

\subsection{States on a retained edge}

Let $H$ be a connected graph and let $e=xy\in E(H)$.
Regard $H$ as a two-terminal graph with ordered terminals $x,y$,
and define
\[
 E_e(H):=C_H(0),\qquad
 P_e(H):=C_H(1),\qquad
 S_e(H):=S_H(0),\qquad
 Q_e(H):=E_e(H)+S_e(H).
\]
Thus $E_e(H)$ and $P_e(H)$ count facet-labeling classes
with terminal difference $0$ and $1$, respectively,
while $S_e(H)$ counts labeling classes that are constant on $e$
and whose tight graph has exactly two components separating
$x$ and $y$.
The quantity \(P_e(H)\) is independent of the ordering of the endpoints $x$ and
$y$.
In fact, the involution $[f]\mapsto[-f]$ gives a bijection between the
facet labelings satisfying
$f(y)-f(x)=1$ and those satisfying $f(y)-f(x)=-1$.
Since every facet labeling satisfies
$
f(y)-f(x)\in\{-1,0,1\},
$
we have
\begin{equation}\label{eq:F-PE}
F(H)=2P_e(H)+E_e(H).
\end{equation}

\begin{example}\label{ex:small-Pe}
We compute $P_e$ for three graphs on four vertices.
\begin{itemize}
    \item[(a)] 
First, let $uv$, $va$, $ab$, and $bu$ be
edges of $C_4$.
Let $e=uv$.
Normalize $f(u)=0$ and $f(v)=1$. The edge inequalities give
$f(a)\in\{0,1,2\}$, $f(b)\in\{-1,0,1\}$, and 
$|f(a)-f(b)|\le 1$.
Among the feasible pairs $(f(a),f(b))$, the tight-edge graph is connected precisely for
$(0,-1)$, $(0,1)$, and
$(2,1)$.
Hence $P_e(C_4)=3$.
\item[(b)] 
Let $e=uv$ be an edge of $K_4$. Again normalize $f(u)=0$ and $f(v)=1$. Each of the other two vertices $a,b$ is adjacent to both $u$ and $v$, so $f(a),f(b)\in\{0,1\}$.
For each of the four possible pairs $(f(a),f(b))$, the tight-edge graph is connected. Thus
$P_e(K_4)=4$.
\item[(c)]
A \emph{diamond} is the graph obtained from $K_4$
by deleting one edge.
Let $D$ be a diamond on vertices $u,v,a,b$, with edges 
$uv$, $ub$, $va$, $vb$ and $ab$,
and let $e=uv$. 
Thus $D/e\cong K_3$. 
After normalizing $f(u)=0$ and $f(v)=1$, the facet labelings are precisely those for which
$(f(a),f(b))
\in
\{(0,0),(1,0),(0,1),(2,1)\}$.
Therefore $P_e(D)=4$.
\end{itemize}
\end{example}


\begin{lemma}\label{lem:edge-contraction-state}
Let $H$ be a connected graph and let $e=xy\in E(H)$. Then $Q_e(H)=F(H/e)$.
\end{lemma}

\begin{proof}
A labeling constant on $e$ is boundary-rooted with boundary
$\{x,y\}$ exactly when its tight graph is connected or has exactly
two components separating $x$ and $y$. These classes are counted
by $E_e(H)$ and $S_e(H)$, respectively.
Lemma~\ref{lem:boundary-contraction} therefore gives
$F(H/e)=E_e(H)+S_e(H)=Q_e(H)$, including $H=K_2$.
\end{proof}

Since $Q_e=E_e+S_e$, equation \eqref{eq:F-PE} can also be written as
\begin{equation}\label{eq:F-PQS}
 F(H)=2P_e(H)+Q_e(H)-S_e(H).
\end{equation}

If two graphs $G_1$ and $G_2$ meet exactly in a common edge $e$,
we write $G_1\cup_e G_2$ for their union, with the edge $e$ retained.

\begin{lemma}\label{lem:edge-transfer}
Suppose that connected graphs $G_1$ and $G_2$ meet exactly in the
common edge $e=xy$, and let
$G=G_1\cup_e G_2$.
Then
\begin{equation*}
 P_e(G)=P_e(G_1)P_e(G_2),\qquad
 Q_e(G)=Q_e(G_1)Q_e(G_2),\qquad
 S_e(G)=S_e(G_1)S_e(G_2).
\end{equation*}
Consequently,
\begin{equation} \label{eq:suguwakaru}
F(G)=2P_e(G_1)P_e(G_2)
      +Q_e(G_1)Q_e(G_2)-S_e(G_1)S_e(G_2).
\end{equation}
\end{lemma}

\begin{proof}
With terminals $x,y$, the graph $G$ is the parallel composition
of $G_1$ and $G_2$, with the duplicate copy of $e$ removed.
Since $e$ is tight at terminal difference $1$, we have
$S_{G_i}(1)=0$ for $i=1,2$.
Applying Lemma~\ref{lem:kfour-composition} at terminal
differences $1$ and $0$, respectively, gives
\[
\begin{aligned}
 P_e(G)
 &=C_G(1)
 =C_{G_1}(1)C_{G_2}(1)
 =P_e(G_1)P_e(G_2),\\
 S_e(G)
 &=S_G(0)
 =S_{G_1}(0)S_{G_2}(0)
 =S_e(G_1)S_e(G_2).
\end{aligned}
\]

Contracting $e$ makes $G/e$ the $1$-sum of $G_1/e$ and $G_2/e$.
Hence Lemma~\ref{lem:edge-contraction-state}
and Proposition~\ref{lem:onesum} give
\[
 Q_e(G)=F(G/e)
 =F(G_1/e)F(G_2/e)
 =Q_e(G_1)Q_e(G_2).
\]
Substituting these three product identities
into~\eqref{eq:F-PQS} gives~\eqref{eq:suguwakaru}.
\end{proof}

We refer to the operation $H\mapsto H\cup_e K_3$ as attaching a
\emph{triangle ear} along $e$.

\begin{lemma}\label{lem:triangle-ear}
Let $G=H\cup_e K_3$, where $H$ is connected.
Then
$F(G)=4P_e(H)+2F(H/e)$.
\end{lemma}

\begin{proof}
For every edge $e$ of $K_3$, we have
$E_e(K_3)=2$, $P_e(K_3)=2$, $S_e(K_3)=0$, and $Q_e(K_3)=2$.
Since $G=H\cup_e K_3$, Lemmas~\ref{lem:edge-contraction-state} and~\ref{lem:edge-transfer} give
$F(G)=4P_e(H)+2Q_e(H)
     =4P_e(H)+2F(H/e)$.
\end{proof}

\section{Connected-partition fibers}\label{sec:fibers}

We first prove the fiber estimate used in the induction for the
long-hole-free bound.

\begin{lemma} \label{lem:lhf-contraction}
Long-hole-free graphs are closed under induced subgraphs
and edge contractions.
\end{lemma}

\begin{proof}
Closure under induced subgraphs is immediate.
Closure under edge contractions follows from
\cite[Lemma~1.4]{DupontBouillardEtAl2025}, which shows that if a
contraction contains a hole of length $k$, then the original graph
contains a hole of length at least $k$.
\end{proof}

Let $H$ be a connected graph, and let
$\mathcal B=(B_1,\ldots,B_p)$ be a partition of $V(H)$ into nonempty
sets such that each $H[B_i]$ is connected.
We call such a partition a \emph{connected partition}.
Fix integer-valued labelings $\phi_i:B_i\to\mathbb Z$ satisfying the
edge inequalities on $H[B_i]$, and let $\phi=(\phi_1,\ldots,\phi_p)$.
We define the corresponding \emph{fiber} as the affine slice
\begin{equation}\label{eq:lhf-cpf}
 \mathcal A(H,\mathcal B,\phi)
 =\left\{[f]\in\Lip(H):
 \begin{array}{l}
 f(u)-f(v)=\phi_i(u)-\phi_i(v)\\
 \text{for all }u,v\in B_i,\ 1\le i\le p
 \end{array}\right\}.
\end{equation}
Thus the label differences within each part are fixed.

\begin{lemma} \label{lem:fiber-basics}
Write $\mathcal A=\mathcal A(H,\mathcal B,\phi)$
and assume that $\mathcal A\ne\emptyset$.
\begin{enumerate}[label={\rm (\roman*)}]
\item The fiber $\mathcal A$ is a bounded polytope.
Every vertex has an integer-valued representative.

\item
Let $1\le r\le p$ and set
$B'=\bigcup_{i=1}^{r}B_i$.
Suppose that $H[B']$ is connected and that
$\psi:B'\to\mathbb Z$ satisfies
\[
|\psi(u)-\psi(v)|\le1
\qquad(uv\in E(H[B']))
\]
and
\[
\psi(u)-\psi(v)=\phi_i(u)-\phi_i(v)
\qquad(1\le i\le r,\ u,v\in B_i).
\]
Let $\mathcal B'=(B',B_{r+1},\ldots,B_p)$,
$\phi'=(\psi,\phi_{r+1},\ldots,\phi_p)$, and
$\widetilde{\mathcal A}=\mathcal A(H,\mathcal B',\phi')$.
Then
\begin{align}\label{fiber_slice_eq}
\widetilde{\mathcal A}
=
\left\{
[f]\in\mathcal A:
f(u)-f(v)=\psi(u)-\psi(v)
\text{ for all }u,v\in B'
\right\}.
\end{align}
Moreover,
$\operatorname{Vert}(\mathcal A)\cap\widetilde{\mathcal A}
\subseteq
\operatorname{Vert}(\widetilde{\mathcal A})$.

\end{enumerate}
\end{lemma}

\begin{proof}
(i)
The fiber $\mathcal A$ is an affine slice of the bounded polytope
$\Lip(H)$, so $\mathcal A$ is a bounded polytope.
Fix $r\in V(H)$ and normalize $f(r)=0$.
Each prescribed equality
\[
f(u)-f(v)=\phi_i(u)-\phi_i(v)
\]
may be written as
\[
f(u)-f(v)\le \phi_i(u)-\phi_i(v),
\qquad
f(v)-f(u)\le \phi_i(v)-\phi_i(u).
\]
All constraints other than the normalization then have the form
$f(u)-f(v)\le b_{uv}$ with $b_{uv}\in\mathbb Z$.
Indeed, an edge inequality gives the two bounds with right-hand
side $1$, while a prescribed difference $f(u)-f(v)=m$
gives right-hand sides $m$ and $-m$.
Before eliminating the coordinate $f(r)$, the coefficient matrix
is the transpose of the node--arc incidence matrix of a directed
multigraph, and is therefore totally unimodular \cite[p.~274, Example~2]{Schrijver1986}.
Deleting the column corresponding to $r$ preserves total
unimodularity. 
Since the constraint matrix is totally unimodular and the
right-hand side is integral, every vertex of the normalized fiber
is integral by \cite[Theorem~19.1]{Schrijver1986}.
Thus every vertex of $\mathcal A$ has an integer-valued representative.

(ii) Since $\psi(u)-\psi(v)=\phi_i(u)-\phi_i(v)$ for all $u,v\in B_i$ and $1\le i\le r$, the definition of the fibers immediately gives \eqref{fiber_slice_eq}. 
The vertex inclusion follows from $\widetilde{\mathcal A}\subseteq\mathcal A$ and the convexity of $\widetilde{\mathcal A}$.
\end{proof}

For the connected partition $\mathcal B=(B_1,\ldots,B_p)$,
let $Q$ be the graph on $\{1,\ldots,p\}$ in which $ij$ is an edge
if some edge of $H$ joins $B_i$ and $B_j$.
The graph $Q$ is connected, since it is obtained by contracting
the connected parts of $H$.

\begin{lemma}\label{lem:fiber-offset-merging}
Let $\mathcal A=\mathcal A(H,\mathcal B,\phi)$ be the fiber
in \eqref{eq:lhf-cpf}.
Let
\begin{align} \label{eq:fiber-offsets}   
\mathcal A'=
\left\{
[a_1,\dots,a_p]\in\mathbb R^p/\mathbb R\mathbf1:
\ell_{ij}\le a_j-a_i\le u_{ij}
\text{ for }ij\in E(Q),\ i<j
\right\},
\end{align}
where, for each $ij\in E(Q)$ with $i<j$,
\[
\begin{aligned}
\ell_{ij}
&=-1 &+
\max_{\substack{xy\in E(H)\\x\in B_i,\ y\in B_j}}
\bigl(\phi_i(x)-\phi_j(y)\bigr),\\
u_{ij}
&=\ 1&+
\min_{\substack{xy\in E(H)\\x\in B_i,\ y\in B_j}}
\bigl(\phi_i(x)-\phi_j(y)\bigr).
\end{aligned}
\]
For $[f]\in\mathcal A$, choose a representative $f$
and let $a_i$ be the common value of
\[
f(x)-\phi_i(x)\qquad(x\in B_i).
\]
We call $a_i$ the offset on $B_i$.
Consider the assignment
$\mu([f])=[a_1,\ldots,a_p]
\in\mathbb R^p/\mathbb R\mathbf1$.

\begin{enumerate}[label={\rm (\roman*)}]
\item
The map $\mu$ is well-defined and gives an
affine isomorphism from $\mathcal A$ onto
$\mathcal A'$.

\item
If $\mathcal A \ne \emptyset$, then $\ell_{ij},u_{ij}\in\mathbb Z$ and 
$u_{ij}-\ell_{ij}\in\{0,1,2\}$.
At every vertex $[a_1,\ldots,a_p]$ of
$\mathcal A'$, all offset differences
$a_j-a_i$ are integers.

\item
Let $1\le r\le p$ and suppose that
$Q[\{1,\ldots,r\}]$ is connected.
Choose integers $c_1,\ldots,c_r$ with $c_1=0$,
and define the affine slice
\[
\mathcal S=
\left\{
[a_1,\ldots,a_p]\in\mathcal A':
a_i-a_1=c_i
\quad(1\le i\le r)
\right\}.
\]
Suppose that $\mathcal S\ne\emptyset$.
Set
\[
B'=\bigcup_{i=1}^{r}B_i,
\qquad
\psi|_{B_i}=\phi_i+c_i
\quad(1\le i\le r),
\]
and define
$\mathcal B'=(B',B_{r+1},\ldots,B_p)$ and $\phi'=(\psi,\phi_{r+1},\ldots,\phi_p)$.
Then $H[B']$ is connected and $\psi$ is
an integer $1$-Lipschitz labeling on $H[B']$.
Writing
$\widetilde{\mathcal A}
=\mathcal A(H,\mathcal B',\phi')$,
we have
$\mu^{-1}(\mathcal S)
=\widetilde{\mathcal A}$ and $
\operatorname{Vert}(\mathcal A)
\cap\widetilde{\mathcal A}
\subseteq
\operatorname{Vert}(\widetilde{\mathcal A})$.
\end{enumerate}
\end{lemma}

\begin{proof}

\noindent
(i)
Let $[f]\in\mathcal A$.
For each $1\le i\le p$, the prescribed differences
on $B_i$ imply that
\[
f(u)-\phi_i(u)=f(v)-\phi_i(v)
\qquad(u,v\in B_i).
\]
Hence there is a constant $a_i\in\mathbb R$ such that
\[
f(x)=\phi_i(x)+a_i
\qquad(x\in B_i).
\]
Replacing $f$ by $f+r\mathbf1$ replaces every
$a_i$ by $a_i+r$. Thus
\[
\mu([f])=[a_1,\ldots,a_p]
\]
is well-defined.
Now let $ij\in E(Q)$ with $i<j$.
For every edge $xy\in E(H)$ with
$x\in B_i$ and $y\in B_j$, we have
\begin{align*}
|f(x)-f(y)|\le1
&\iff
|a_i+\phi_i(x)-a_j-\phi_j(y)|\le1\\
&\iff
\phi_i(x)-\phi_j(y)-1
\le a_j-a_i \le
\phi_i(x)-\phi_j(y)+1.
\end{align*}
Taking the intersection over all such edges gives
\[
\ell_{ij}\le a_j-a_i\le u_{ij}.
\]
Hence $\mu(\mathcal A)\subseteq\mathcal A'$.

Conversely, for $[a_1,\ldots,a_p]\in\mathcal A'$,
define $f:V(H)\to\mathbb R$ by
\[
f(x)=\phi_i(x)+a_i
\qquad(x\in B_i).
\]
Since each $\phi_i$ is $1$-Lipschitz on $H[B_i]$ and the defining inequalities of $\mathcal A'$ ensure the edge inequalities for edges joining distinct $B_i$ and $B_j$, $f$ is $1$-Lipschitz on $H$. Hence $[f]\in\mathcal A$.
This construction is independent of the representative
of $[a_1,\ldots,a_p]$ and is inverse to $\mu$.

Therefore $\mu:\mathcal A\to\mathcal A'$
is an affine isomorphism.

\smallskip

\noindent
(ii)
Note that 
\begin{align} \label{eq:cap_lu}
[\ell_{ij},u_{ij}]
=
\bigcap_{\substack{xy\in E(H)\\x\in B_i,\ y\in B_j}}
\left[
\phi_i(x)-\phi_j(y)-1,\,
\phi_i(x)-\phi_j(y)+1
\right].
\end{align}
Since $\mathcal A$ is nonempty, part~(i) implies that $\mathcal A'$ is nonempty.
Hence the intersection contains a feasible difference $a_j-a_i$
and is therefore nonempty.
Each interval in the intersection has integer endpoints
and length two. Thus $\ell_{ij},u_{ij}\in\mathbb Z$ and
$u_{ij}-\ell_{ij}\in\{0,1,2\}$.

Now let $[a_1,\ldots,a_p]$ be a vertex of $\mathcal A'$.
By part~(i), its inverse image $\mu^{-1}([a_1,\ldots,a_p])$ is a vertex
of $\mathcal A$. Lemma~\ref{lem:fiber-basics} (i)
gives an integer-valued representative $f$ of this class.
The corresponding offsets satisfy
\[
 a_i=f(x)-\phi_i(x)\in\mathbb Z
 \qquad(x\in B_i).
\]
Since changing the representative adds the same constant
to all offsets, every offset difference $a_j-a_i$
is integral.

\smallskip

\noindent
(iii)
Since $Q[\{1,\ldots,r\}]$ and each $H[B_i]$ are
connected, $H[B']$ is connected.

Since $\mathcal S\ne\emptyset$ and $\mu$ is an isomorphism,
choose $[f]\in\mu^{-1}(\mathcal S)$.
Choose a representative $f$ and let $a_i$ be its offsets,
so that $f(x)=a_i+\phi_i(x)$ for $x\in B_i$.
For $x\in B_i$, $1\le i\le r$, we have
\[
f(x)=a_i+\phi_i(x)
=a_1+c_i+\phi_i(x)
=a_1+\psi(x).
\]
Hence, for every $uv\in E(H[B'])$,
$|\psi(u)-\psi(v)|
=|f(u)-f(v)|\le1$.
Thus $\psi$ is a valid prescribed labeling on $B'$.

Now let $[f]\in\mathcal A$, choose a representative $f$,
and let $a_i$ be its offsets.
Since $c_1=0$, we have $\psi=\phi_1$ on $B_1$,
and hence $f-\psi=a_1$ there.
Thus, if $f-\psi$ is constant on $B'$, that constant
must be $a_1$.
We therefore have
\begin{align*}
\mu([f])\in\mathcal S
&\iff a_i-a_1=c_i
       \quad(1\le i\le r)\\
&\iff f(x)-\psi(x)=a_1
       \quad(x\in B')\\
&\iff f(u)-f(v)=\psi(u)-\psi(v)
       \quad(u,v\in B').
\end{align*}
Consequently, Lemma~\ref{lem:fiber-basics} (ii) gives
$\mu^{-1}(\mathcal S)
=\mathcal A(H,\mathcal B',\phi')
=\widetilde{\mathcal A}$
and
$
\operatorname{Vert}(\mathcal A)
\cap\widetilde{\mathcal A}
\subseteq
\operatorname{Vert}(\widetilde{\mathcal A}).
$
\end{proof}

With the notation of Lemma~\ref{lem:fiber-offset-merging},
define
\[
c_{ij}:=\frac{\ell_{ij}+u_{ij}}{2}
\qquad(ij\in E(Q),\ i<j),
\]
and set $c_{ji}:=-c_{ij}$.
For an oriented cycle $C=i_1i_2\cdots i_ki_1$ of $Q$,
its \emph{center sum} is
\[
\sigma(C):=\sum_{s=1}^{k}c_{i_s,i_{s+1}},
\qquad i_{k+1}:=i_1.
\]
Reversing the orientation changes the sign of $\sigma(C)$,
so its vanishing is independent of the orientation.

\begin{lemma}\label{lem:fiber-dichotomy}
With the notation above, suppose that $H$ is long-hole-free
and $u_{ij}-\ell_{ij}=2$ for every $ij\in E(Q)$ with $i<j$.
Then all centers $c_{ij}$ are integers, and
\[
\mathcal A'
=
\bigl\{[a]\in\mathbb R^p/\mathbb R\mathbf 1:
|a_j-a_i-c_{ij}|\le1
\text{ for every }ij\in E(Q),\ i<j\bigr\}.
\]
Furthermore, every oriented triangle $C$ of $Q$ satisfies
\begin{equation}\label{eq:tri_sum_eq}
\sigma(C)\in\{-1,0,1\}.
\end{equation}
Exactly one of the following holds:
\begin{enumerate}[label={\rm (\roman*)}]
\item
Every cycle of $Q$ has center sum zero.
Equivalently, there exists $b=(b_1,\ldots,b_p)\in\mathbb Z^p$
such that
\[
c_{ij}=b_j-b_i
\qquad(ij\in E(Q)).
\]
In this case,
\[
\mathcal A'=[b]+\Lip(Q)
\quad\text{in }\mathbb R^p/\mathbb R\mathbf1,
\]
and the map
\[
\mathcal A\longrightarrow\Lip(Q),
\qquad
[f]\longmapsto\mu([f])-[b],
\]
is an affine isomorphism.

\item
Some triangle $C$ of $Q$ has nonzero center sum.
\end{enumerate}
\end{lemma}

\begin{proof}
Fix an edge $ij\in E(Q)$ with $i<j$.
By \eqref{eq:cap_lu}, the interval $[\ell_{ij},u_{ij}]$
is the intersection of the intervals
\[
\left[
\phi_i(x)-\phi_j(y)-1,\,
\phi_i(x)-\phi_j(y)+1
\right]
\qquad
(xy\in E(H),\ x\in B_i,\ y\in B_j).
\]
Each of these intervals has length two.
Since their intersection also has length two,
they all coincide with $[\ell_{ij},u_{ij}]$.
Consequently,
\[
c_{ij}=\phi_i(x)-\phi_j(y)\in\mathbb Z
\]
for every edge $xy$ with $x\in B_i$ and $y\in B_j$.
The graph $Q$ is obtained by contracting spanning trees in the parts,
so it is connected and long-hole-free by Lemma~\ref{lem:lhf-contraction}.

After relabeling the parts, let
$D=1\,2\cdots k\,1$ be an induced cycle of $Q$,
with indices taken modulo $k$.
For each $i$, choose an edge
$
y_i x_{i+1}\in E(H)$,
$y_i\in B_i$, and $x_{i+1}\in B_{i+1}$.
Since each $H[B_i]$ is connected, choose a simple path $P_i$
in $H[B_i]$ from $x_i$ to $y_i$, allowing $P_i$ to have length
zero when $x_i=y_i$. The paths $P_i$, together with the cross
edges $y_i x_{i+1}$, form a cycle in $H$. Among all such choices,
let $C$ be one for which $|E(C)|$ is minimum.
Figure~\ref{fig:bb-cycle-lifting} illustrates the case
$k=3$ and $|E(C)|=4$.
\input{fig_cycle_lifting.tex}

We claim that $C$ is induced. Suppose that $C$ has a chord $uv$.
Since $D$ is an induced cycle of $Q$, the
endpoints $u$ and $v$ must lie either in the same part $B_i$ or
in two consecutive parts $B_i$ and $B_{i+1}$. In the first case,
the chord $uv$ shortcuts a nontrivial subpath of $P_i$. In the
second case, it may be used as the cross edge between $B_i$ and
$B_{i+1}$, shortening the corresponding terminal segment of
$P_i$, the original cross edge, and the initial segment of
$P_{i+1}$. In either case we obtain a shorter cycle of the same
form, still visiting the parts
$B_1,B_2,\ldots,B_k$
in this cyclic order, contradicting the minimality of $C$.
Hence $C$ is induced.

The cycle $C$ contains at least one cross edge for each edge of
the cycle in $Q$, so $k\le |E(C)|$.
Since $H$ is long-hole-free and $C$ is induced,
$|E(C)|\le4$.
Therefore
$(k,|E(C)|) \in \{(3,3),(3,4),(4,4)\}$.
Let $\lambda_i$ be the number of
edges on the path $P_i$.
Since $\phi_i$ satisfies the edge inequalities on $H[B_i]$,
\[
\begin{aligned}
\left|\sigma(D)\right|=
\left|\sum_{i=1}^k c_{i,i+1}\right|
&=
\left|\sum_{i=1}^k
\bigl(\phi_i(y_i)-\phi_{i+1}(x_{i+1})\bigr)\right|\\
&=
\left|\sum_{i=1}^k
\bigl(\phi_i(y_i)-\phi_i(x_i)\bigr)\right|\\
&\le
\sum_{i=1}^k
\left|\phi_i(y_i)-\phi_i(x_i)\right|\\
&\le
\sum_{i=1}^k \lambda_i
=
|E(C)|-k
\le 4-k.
\end{aligned}
\]
Hence every induced $4$-cycle of $Q$ has center sum zero, and every
triangle of $Q$ satisfies \eqref{eq:tri_sum_eq}.
If some triangle has nonzero center sum, then (ii) holds.

We may assume that every triangle of $Q$ has center sum zero.
Since every induced $4$-cycle of $Q$ has center sum zero, 
and since $Q$ is long-hole-free, every induced cycle of $Q$ has center sum zero.
Now let $D$ be any oriented cycle of $Q$.
If $D$ has a chord $ij$, this chord divides $D$ into
two smaller cycles $D_1$ and $D_2$.
Orient both cycles so that they follow the orientation of $D$
along the inherited edges.
They then traverse the chord in opposite directions.
Since $c_{ij}+c_{ji}=0$, we obtain
\[
\sigma(D)=\sigma(D_1)+\sigma(D_2).
\]
See Figure~\ref{fig:cycle-chord-splitting}.
Induction on the length of $D$ therefore shows that
every cycle of $Q$ has center sum zero.
\input{fig_cycle_chord_splitting}

Choose a spanning tree $T$ of $Q$ rooted at $1$,
and set $b_1=0$.
For each $i\ne1$, let $1=v_0,v_1,\ldots,v_m=i$
be the unique tree path from $1$ to $i$, and define
\[
b_i:=\sum_{t=0}^{m-1}c_{v_t v_{t+1}}.
\]
Since every $c_{ij}$ is an integer, all $b_i$ are integers.
By construction, $c_{ij}=b_j-b_i$ for every edge $ij$ of $T$. For any edge $ij\in E(Q)$ not in $T$, the unique tree path from $i$ to $j$, together with the edge $ji$, forms a cycle. Since its center sum is zero, we also have $c_{ij}=b_j-b_i$. Thus,
\[
c_{ij}=b_j-b_i\qquad(ij\in E(Q)).
\]
Writing $b=(b_1,\ldots,b_p)$, we obtain
\begin{align*}
\mathcal A'
&=
\left\{
[a]\in\mathbb R^p/\mathbb R\mathbf1:
|a_j-a_i-c_{ij}|\le1
\quad(ij\in E(Q))
\right\}\\
&=
\left\{
[a]\in\mathbb R^p/\mathbb R\mathbf1:
|(a_j-b_j)-(a_i-b_i)|\le1
\quad(ij\in E(Q))
\right\}\\
&=[b]+\Lip(Q).
\end{align*}
Thus the map
$[f]\longmapsto\mu([f])-[b]$
is an affine isomorphism from $\mathcal A$
onto $\Lip(Q)$, proving (i).
\end{proof}

\begin{lemma}\label{lem:lhf-proper-fiber}
Fix $N\ge2$ and assume the Braun--Bruegge bound for every connected
long-hole-free graph of order less than $N$, with
$F(K_1)=W_0=1$.
If $H$ is connected and long-hole-free and
$\mathcal B=(B_1,\ldots,B_p)$ is a connected partition with $p<N$, then
$f_0(\mathcal A(H,\mathcal B,\phi))\le W_{p-1}$.
\end{lemma}

\begin{proof}
Fix $H$. We prove the assertion by induction on the number
$p$ of parts, simultaneously for all connected partitions
$\mathcal B$ of $V(H)$ and all prescribed integer
$1$-Lipschitz labelings on their parts.

Let $\mathcal A=\mathcal A(H,\mathcal B,\phi)$.
If $\mathcal A=\emptyset$, then
$f_0(\mathcal A)=0\le W_{p-1}$ for any $p$.
We may therefore assume that $\mathcal A\ne\emptyset$.
If $p=1$, then $\mathcal A$ is a point, and hence
$f_0(\mathcal A)=1=W_0$.
We may thus assume that $p\ge2$.

By Lemma~\ref{lem:fiber-offset-merging} (ii), every interval $[\ell_{ij},u_{ij}]$ in
\eqref{eq:fiber-offsets} satisfies
$\ell_{ij},u_{ij}\in\mathbb Z$ and 
$u_{ij}-\ell_{ij}\in\{0,1,2\}$.
At every vertex $[a_1,\ldots,a_p]$ of $\mathcal A'$,
all offset differences $a_j-a_i$ are integers.
\medskip

\noindent
{\bf Case 1}
($u_{ij}-\ell_{ij}\le1$ for some
$ij\in E(Q)$ with $i<j$){\bf .}
At every vertex of $\mathcal A'$, the difference $a_j-a_i$
is an integer in $[\ell_{ij},u_{ij}]$.
Since $u_{ij}-\ell_{ij}\le1$, it takes at most two values.
Fix one such value \(r\), and let
\[
\mathcal S_r
=
\{[a]\in\mathcal A' : a_j-a_i=r\}.
\]
By Lemma~\ref{lem:fiber-offset-merging} (iii), the slice
\(\mathcal S_r\) corresponds to a fiber obtained by merging
\(B_i\) and \(B_j\). This fiber has \(p-1\) parts.
Now let \([f]\) be a vertex of \(\mathcal A\) such that
\(\mu([f])\in\mathcal S_r\). Since \(\mu\) is an affine
isomorphism, \(\mu([f])\) is a vertex of \(\mathcal A'\).
Since \(\mu([f])\) is a vertex of \(\mathcal A'\) and
belongs to the convex subset \(\mathcal S_r\), it is also
a vertex of \(\mathcal S_r\).
Hence the point corresponding to \(\mu([f])\) is a vertex
of the fiber obtained by merging \(B_i\) and \(B_j\).
By the induction hypothesis, that fiber has at most
\(W_{p-2}\) vertices. Thus there are at most \(W_{p-2}\)
vertices \([f]\) of \(\mathcal A\) with
\(\mu([f])\in\mathcal S_r\).
%
Since there are at most two possible values of \(a_j-a_i\) at vertices,
these slices cover all vertices of \(\mathcal A'\). 
Hence
\[
f_0(\mathcal A)\le2W_{p-2}\le W_{p-1}.
\]

\noindent
{\bf Case 2}
($u_{ij}-\ell_{ij}=2$ for every
$ij\in E(Q)$ with $i<j$){\bf .}
Then exactly one of (i) and (ii) in Lemma~\ref{lem:fiber-dichotomy} holds.

\noindent
{\bf Case 2.1} (Lemma~\ref{lem:fiber-dichotomy} (i) holds){\bf .}
Then $\mathcal A\cong\Lip(Q)$. The graph $Q$ is connected, long-hole-free,
and has $p<N$ vertices. The smaller-order hypothesis therefore gives
\[
 f_0(\mathcal A)=F(Q)\le W_{p-1}.
\]

\noindent
{\bf Case 2.2} (Lemma~\ref{lem:fiber-dichotomy} (ii) holds){\bf .}
Since $Q$ contains a triangle in this case,
we have $p\ge 3$.
By Lemma~\ref{lem:fiber-dichotomy}, a triangle with nonzero center
sum has center sum $1$ or $-1$.
Orient such a triangle $ijk$ so that
$c_{ij}+c_{jk}+c_{ki}=-1$.
At each fiber vertex, put
\[
 t_{ij}=a_j-a_i-c_{ij},\quad
 t_{jk}=a_k-a_j-c_{jk},\quad
 t_{ki}=a_i-a_k-c_{ki}.
\]
Then
\[
 (t_{ij},t_{jk},t_{ki})\in\{-1,0,1\}^3,
 \qquad t_{ij}+t_{jk}+t_{ki}=1.
\]
The possible triples are precisely the permutations of
$(1,0,0)$ and $(1,1,-1)$, giving six possibilities.
Fix one of these six triples. The values
\[
r:=a_j-a_i=c_{ij}+t_{ij},
\qquad
s:=a_k-a_j=c_{jk}+t_{jk}
\]
are then fixed integers. In particular, \(a_k-a_i=r+s\).
Let \(\mathcal S\) be the slice of \(\mathcal A'\) defined
by \(a_j-a_i=r\) and \(a_k-a_j=s\), and suppose that
\(\mathcal S\ne\emptyset\). Since \(i,j,k\) form a triangle
of \(Q\), Lemma~\ref{lem:fiber-offset-merging} (iii) shows
that \(\mu^{-1}(\mathcal S)\) is the fiber obtained by
merging \(B_i\), \(B_j\), and \(B_k\). This fiber has
\(p-2\) parts.
Every vertex of \(\mathcal A\) contained in
\(\mu^{-1}(\mathcal S)\) is also a vertex of this fiber,
because the fiber is a convex subset of \(\mathcal A\).
By the induction hypothesis, it has at most \(W_{p-3}\)
vertices. Since the six slices cover all vertices of
\(\mathcal A'\), it follows that
\[
f_0(\mathcal A)\le 6W_{p-3}\le W_{p-1}.
\]
\end{proof}

\begin{example} \label{ex:prism-fibers}
Let $R$ be the triangular prism with triangles $v_1v_2v_3$ and
$w_1w_2w_3$ and matching edges $v_iw_i$.
Partition $V(R)$ into
$B_0=\{w_1,w_2,w_3\}$, $B_1=\{v_1\}$, $B_2=\{v_2\}$, and $B_3=\{v_3\}$.
The quotient graph is $Q=K_4$.

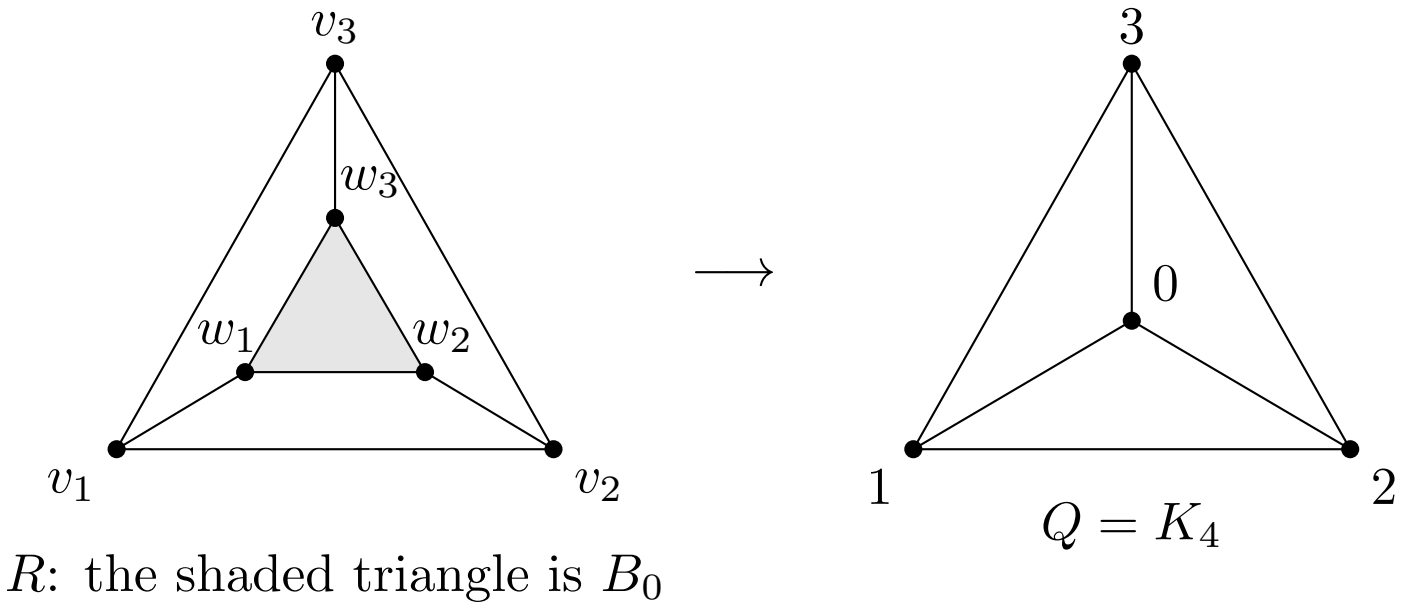
\begin{center}
\begin{tikzpicture}[scale=.85,every node/.style={font=\small}]
\coordinate (a1) at (-1.7,0);
\coordinate (a2) at (1.7,0);
\coordinate (a3) at (0,3);
\coordinate (b1) at (-.7,.6);
\coordinate (b2) at (.7,.6);
\coordinate (b3) at (0,1.8);
\fill[gray!20] (b1)--(b2)--(b3)--cycle;
\draw (a1)--(a2)--(a3)--cycle;
\draw (b1)--(b2)--(b3)--cycle;
\draw (a1)--(b1) (a2)--(b2) (a3)--(b3);
\foreach \v in {a1,a2,a3,b1,b2,b3}
  \fill (\v) circle (2pt);
\node[below left] at (a1) {$v_1$};
\node[below right] at (a2) {$v_2$};
\node[above] at (a3) {$v_3$};
\node[above] at (b1) {$w_1$\ \ \ };
\node[above] at (b2) {\ \ $w_2$};
\node[above] at (b3) {\ \ \ \ $w_3$};
\node at (0,-1) {$R$: the shaded triangle is $B_0$};
\node at (3.1,1.35) {$\longrightarrow$};
\coordinate (q1) at (4.5,0);
\coordinate (q2) at (7.9,0);
\coordinate (q3) at (6.2,3);
\coordinate (q0) at (6.2,1);
\draw (q1)--(q2)--(q3)--cycle;
\draw (q0)--(q1) (q0)--(q2) (q0)--(q3);
\foreach \v in {q0,q1,q2,q3}
  \fill (\v) circle (2pt);
\node[below left] at (q1) {$1$};
\node[below right] at (q2) {$2$};
\node[above] at (q3) {$3$};
\node[above right] at (q0) {$0$};
\node at (6.2,-.6) {$Q=K_4$};
\end{tikzpicture}
\end{center}

Prescribe $\phi_i(v_i)=0$ on the singleton parts.
We compare two choices of $\phi_0$ on $B_0$.
In each case, 
normalize the offset on \(B_0\) to \(a_0=0\).
Since \(\phi_i(v_i)=0\), the offset on \(B_i\) is
\(a_i=f(v_i)\) for \(i=1,2,3\).

\smallskip
\noindent\textup{(a)}
If $\phi_0(w_1)=\phi_0(w_2)=\phi_0(w_3)=0$, then the constraints are
\[
 |a_i|\le1\quad(1\le i\le3),\qquad
 |a_i-a_j|\le1\quad(1\le i<j\le3).
\]
All interval centers vanish, and hence these are precisely the
defining inequalities of \(\Lip(Q)=\Lip(K_4)\).
The fiber is therefore represented by the coordinates
\((a_0,a_1,a_2,a_3)\) with \(a_0=0\).
This is Lemma~\ref{lem:fiber-dichotomy} (i).
It has $F(K_4)=14$ vertices.
None of these fiber vertices is a vertex of $\Lip(R)$;
see Lemma~\ref{lem:prism-states} (i).
Thus taking a fiber can create new vertices.


\smallskip
\noindent\textup{(b)}
Now prescribe $
 (\phi_0(w_1),\phi_0(w_2),\phi_0(w_3))=(0,0,1)$.
The constraints become
\[
 |a_1|\le1,\qquad |a_2|\le1,\qquad |a_3-1|\le1,
 \qquad |a_i-a_j|\le1\quad(1\le i<j\le3).
\]
Every aggregated interval still has width two, but now
\[
 c_{01}=c_{02}=0,\qquad c_{03}=1,\qquad
 c_{ij}=0\quad(1\le i<j\le3).
\]
The triangle $0,1,3$ has center sum $ c_{01}+c_{13}+c_{30}=-1$,
so this is Lemma~\ref{lem:fiber-dichotomy} (ii).
The variables used in Lemma~\ref{lem:lhf-proper-fiber} are explicitly
\[
 t_{01}=a_1,\qquad t_{13}=a_3-a_1,\qquad t_{30}=1-a_3.
\]
At a fiber vertex, these are in $\{-1,0,1\}$ and sum to $1$.
They therefore form one of the six permutations of $(1,0,0)$
or $(1,1,-1)$.
Fixing such a triple fixes $a_1,a_3$ and merges $B_0,B_1,B_3$.
The remaining offset $a_2$ lies in the interval
\[
 [-1,1]\cap[a_1-1,a_1+1]\cap[a_3-1,a_3+1].
\]
Each nonempty slice has at most two vertices, and
Lemma~\ref{lem:fiber-offset-merging} (iii) preserves every original
fiber vertex in its slice. Thus the six slices give
\[
 f_0(\mathcal A)\le6\cdot2=12\le W_3=14.
\]
This illustrates the three-part merging step without using any
smaller-order Braun--Bruegge hypothesis.
The count is an upper bound because a slice can have additional
vertices. The exact count is nine. Indeed, the prescribed differences on $B_0$
are equivalent to the two tight edge equalities
\[
 f(w_3)-f(w_1)=f(w_3)-f(w_2)=1.
\]
Thus this fiber is a face of $\Lip(R)$, and its vertices are precisely
the facet labelings with this boundary.
These nine extensions will be counted in
Lemma~\ref{lem:prism-states}, using the symmetry between the two triangles.
\end{example}

\begin{corollary}\label{cor:lhf-local-inductive}
Fix $N\ge2$ and assume the Braun--Bruegge bound for every connected
long-hole-free graph of order less than $N$, with
$F(K_1)=W_0=1$.
If $H$ is connected and long-hole-free and $|V(H)|-1<N$, then
for every edge $e$ of $H$,
$P_e(H)\le W_{|V(H)|-2}$.
\end{corollary}

\begin{proof}
Write $e=xy$ and $n=|V(H)|$. The polytope
\[
 \mathcal A
 =\{[f]\in\operatorname{Lip}(H):f(y)-f(x)=1\}
\]
is a face of $\operatorname{Lip}(H)$, whose vertices are precisely
the facet-labeling classes counted by $P_e(H)$.
Thus $P_e(H)=f_0(\mathcal A)$.

Regard $\mathcal A$ as the fiber with one part $\{x,y\}$,
prescribed labels $0,1$, and all remaining parts singletons.
Since this partition has $n-1<N$ parts, Lemma~\ref{lem:lhf-proper-fiber} gives
$P_e(H)=f_0(\mathcal A)\le W_{n-2}$.
\end{proof}

\section{Atoms and proof of the long-hole-free bound}\label{sec:atoms}

A \emph{clique cutset} (or \emph{clique separator}) of a connected graph
$G$ is a clique $C\subseteq V(G)$ such that $G-C$ is disconnected.
An \emph{atom} is a connected graph without a clique cutset.
A graph is \emph{chordal bipartite} if it is bipartite and has no induced
cycle of length at least six. A \emph{matched co-bipartite graph} consists
of two disjoint cliques of equal size, with the edges between them
forming a perfect matching.
For example, a triangular prism is matched co-bipartite.

We use the
following consequence of the standard clique-separator decomposition and
the structural theorem of Berry, Brandst\"adt, Giakoumakis, and Maffray.
For background on clique separators see Tarjan~\cite{Tarjan1985} and
Brandst\"adt--Giakoumakis--Maffray~\cite{BrandstadtGiakoumakisMaffray2012}.

\begin{proposition} \label{thm:peripheral-atom-structure}
Let $G$ be connected, diamond-free, $K_4$-free, and long-hole-free.
Then either $G$ is an atom, or there is a clique cutset $C$ and a
component $D$ of $G-C$ such that $J=G[C\cup D]$
is an atom. In either case, every such atom is complete, bipartite,
or a triangular prism.
\end{proposition}

\begin{proof}
If $G$ is not an atom, the required clique cutset and component are
given by \cite[Theorem~5.1]{ChiarelliEtAl2021}.
By \cite[Theorem~4.1]{BerryEtAl2015}, every diamond-free
long-hole-free atom is complete, matched co-bipartite, or chordal
bipartite. 
In a
$K_4$-free matched co-bipartite graph, each of the two cliques has
size at most three. Hence the only possibilities are $K_2$, $C_4$,
and the triangular prism; the first two are bipartite.
%
\end{proof}


We use the triangular prism $R$ and the vertex labels from
Example~\ref{ex:prism-fibers}.
Boundary-rooted labelings are defined in
Subsection~\ref{subsec:two-terminal-profiles}.
A nonconstant integer $1$-Lipschitz labeling of a triangle can be
normalized to have minimum zero and maximum one; there are six choices.

\begin{lemma}\label{lem:prism-states}
Let $R$ be the triangular prism with triangles
$A=\{v_1,v_2,v_3\}$, $B=\{w_1,w_2,w_3\}$,
and matching edges $v_iw_i$ for $i=1,2,3$.
Let $T$ be either $A$ or $B$.
\begin{enumerate}[label={\rm (\roman*)}]
\item
An integer $1$-Lipschitz labeling $f$ of $R$ is a facet labeling
if and only if its restrictions to both $A$ and $B$ are nonconstant
and at least one edge $v_iw_i$ is tight.

\item
Each of the six normalized nonconstant labelings of $T$ has exactly
nine boundary-rooted extensions to $R$. Consequently, $F(R)=54$.

\end{enumerate}
\end{lemma}


\begin{proof}
An integer $1$-Lipschitz labeling of a triangle is either constant or takes
two consecutive values; in the latter case its tight-edge graph is
connected.

\medskip

\noindent
{\rm (i)}
For the if direction, the tight graphs on $A$ and $B$ are
connected, and a tight matching edge joins them.
Hence $\T_f$ is connected.

Suppose that a facet labeling $f$ of $R$ is constant on $A$, say
$f(v_1)=f(v_2)=f(v_3)=c$. Then no edge of $A$ is tight. Since
$\T_f$ is connected, each $v_i$ must therefore be joined to $B$ by
a tight edge. Hence all three matching edges $v_iw_i$ are tight, so
$f(w_i)\in\{c-1,c+1\}$ for $i=1,2,3$.
Since $B$ is a triangle and $f$ is $1$-Lipschitz, the values on $B$
cannot include both $c-1$ and $c+1$. Thus
$f(w_1)=f(w_2)=f(w_3)$, and the only tight edges are the three
matching edges. Hence $\T_f$ has three connected components, a
contradiction. By symmetry, a facet labeling cannot be constant on
$B$ either.
Finally, since $\T_f$ is connected, at least one matching edge
must be tight.

\medskip

\noindent
{\rm (ii)}
Fix a normalized nonconstant labeling on the boundary triangle $A$.
By symmetry and sign reversal, we may assume that
$\bigl(f(v_1),f(v_2),f(v_3)\bigr)=(0,0,1)$.
We count its boundary-rooted extensions to $R$.
Since the tight-edge graph on $A$ is connected,
every boundary-rooted extension is a facet labeling.
By (i), its restriction to $B$ is nonconstant.
Let $m=\min\{f(w_1),f(w_2),f(w_3)\}$.
Since the restriction to $B$ is nonconstant, its labels are precisely
$m$ and $m+1$. The matching-edge inequalities imply
$m\in\{-1,0,1\}$.
\begin{itemize}
    \item 
If $m=-1$, then $f(w_3)=0$ and
$f(w_1),f(w_2)\in\{-1,0\}$, with at least one of $f(w_1),f(w_2)$
equal to $-1$. Thus there are three possibilities, all having a
tight matching edge.

\item
If $m=0$, there are six nonconstant $\{0,1\}$-labelings of $B$.
Exactly one of them, namely
$\bigl(f(w_1),f(w_2),f(w_3)\bigr)=(0,0,1)$,
has no tight matching edge. Hence there are five admissible
extensions.
\item
If $m=1$, the only possibility is
$\bigl(f(w_1),f(w_2),f(w_3)\bigr)=(1,1,2)$,
which has tight matching edges.
\end{itemize}

Therefore the boundary labeling $(0,0,1)$ has
$3+5+1=9$ boundary-rooted extensions. By symmetry, the same holds
for each of the six normalized nonconstant labelings of $A$.
All these extensions are facet labelings, and every facet labeling of
$R$ restricts nonconstantly to $A$. Hence
$F(R)=6\cdot9=54$.
%
\end{proof}

For graphs $H$ and $R$ with a common clique $C$, their \emph{clique sum}
$H\cup_C R$ is their union with $V(H)\cap V(R)=C$ and no edges between
$V(H)\setminus C$ and $V(R)\setminus C$. All edges of the common clique
are retained.

\begin{proposition}\label{prop:atom-attachment}
Let $G=H\cup_C J$ be a connected long-hole-free graph
expressed as a clique sum, where $H$ is connected,
$2\le |C|\le3$, and $J$ is either a $2$-connected
bipartite graph or a triangular prism.
We allow $H=C$.
Suppose that the Braun--Bruegge upper bound holds for every
connected long-hole-free graph with fewer than $|V(G)|$
vertices, with $F(K_1)=W_0=1$.
Then $F(G)<W_{|V(G)|-1}$.
\end{proposition}

\begin{proof}
Put $n=|V(G)|$ and $j=|V(J)|$.
Let $M$ be the number of boundary-rooted labeling classes
of $J$ with boundary $C$.
Every facet labeling of $G$ restricts to such a labeling:
a tight component in $J$ disjoint from $C$ could not connect
to the rest of the tight graph of $G$.

Fix a boundary-rooted labeling class $[g]$ of $J$
with boundary $C$, and choose an integer-valued
representative $g$.
The labelings extending this class form the fiber
\[
\mathcal A_g
=
\left\{
[f]\in\Lip(G):
f(x)-f(y)=g(x)-g(y)
\quad\text{for all }x,y\in V(J)
\right\}.
\]
Its connected partition has $V(J)$ as one part
and each vertex outside $J$ as a singleton part.
This partition has $n-j+1<n$ parts.
Every vertex of $\Lip(G)$ belongs to exactly one of these
fibers, according to its restriction class on $J$.
Moreover, every vertex of $\Lip(G)$ lying in a fiber
remains a vertex of that fiber.
Each fiber has $n-j+1$ parts, so
Lemma~\ref{lem:lhf-proper-fiber}, applied with $N=n$,
bounds its number of vertices by $W_{n-j}$.
Summing over the $M$ boundary-rooted labeling classes gives
\[
F(G)\le M W_{n-j}.
\]
It therefore suffices to show $M<W_{j-1}$, since
Lemma~\ref{lem:Wsuper} then gives
\[
F(G)<W_{j-1}W_{n-j}\le W_{n-1}.
\]

Suppose first that $J$ is bipartite.
Then $j\ge4$ and $C=e$ is an edge.
Since $J$ is $2$-connected and long-hole-free, it contains
an induced $4$-cycle $D$.
By Proposition~\ref{prop:bipartite-known}, every edge of $J$
is tight in every facet labeling.
Fix a vertex $r\in V(D)$ and normalize its label to zero.
Along an orientation of $D$, the label increments must be
two $+1$'s and two $-1$'s, giving $\binom42=6$ possible
labelings on $D$.

Delete one edge of $D$ and extend the resulting tree
to a spanning tree $T$ of $J$, rooted at $r$.
Fix one of the six labelings on $D$.
Assign labels to the vertices outside $D$ in an order
in which each parent precedes its children.
Since every tree edge is tight, each new label differs
from its parent's label by $1$ or $-1$.
There are $j-4$ vertices outside $D$, so there are at most
$2^{j-4}$ extensions.
Using $W_2=6$ and repeatedly applying
$2W_d\le W_{d+1}$, we obtain
\[
F(J)\le6\cdot2^{j-4}\le W_{j-2}.
\]
The boundary-rooted classes nonconstant on $e=xy$
are precisely the facet-labeling classes.
Indeed, for such a class, the edge $xy$ is tight,
so $x$ and $y$ lie in the same component of
the tight-edge graph. Since every tight component
meets $\{x,y\}$, the tight-edge graph is connected.
Conversely, Proposition~3.4 shows that every
facet labeling of the bipartite graph $J$
is nonconstant on $e$.
By Lemma~\ref{lem:boundary-contraction}, the classes constant
on $e$ are counted by $F(J/e)$.
Since $J/e$ is connected and long-hole-free and has
$j-1<n$ vertices, the smaller-order hypothesis gives
\[
M=F(J)+F(J/e)
\le2W_{j-2}<W_{j-1}.
\]

Now suppose that $J$ is the triangular prism, 
with triangles
$A=\{v_1,v_2,v_3\}$, $B=\{w_1,w_2,w_3\}$,
and matching edges $v_iw_i$ for $i=1,2,3$.
We first count all integer $1$-Lipschitz labelings
$f:V(J)\to\mathbb Z$ modulo addition of a constant.
Normalize $f$ by requiring $\min_{a\in A}f(a)=0$.
If $f$ is constant on $A$, then $f(v_i)=0$ for every $i$.
In this case, the label vector on $B$ belongs to
$\{-1,0\}^3\cup\{0,1\}^3$, giving $15$ possibilities.
For each of the six nonconstant labelings on $A$,
Lemma~5.2 gives nine facet extensions.
There are exactly three further integer
$1$-Lipschitz extensions.
To see this, by symmetry we may assume that
the fixed labeling on $A$ is $(0,0,1)$.
If the labeling on $B$ is constant,
the matching-edge inequalities force its
common value to be either $0$ or $1$.
If the labeling on $B$ is nonconstant but
the labeling on $J$ is not a facet labeling,
Lemma~\ref{lem:prism-states} (i) implies that no matching edge
is tight. Since all labels are integers,
this forces $f(w_i)=f(v_i)$ for each $i=1,2,3$.
Hence the three nonfacet extensions are
precisely the two constant labelings on $B$
and the labeling that agrees with $A$
along every matching edge.
%
Thus there are
\[
15+6(9+3)=87
\]
integer $1$-Lipschitz labeling classes in total.

Choose distinct vertices $x,y\in C$.
Consider the four labelings $f$ defined by
\[
(f(x),f(y))\in\{(1,0),(-1,0),(0,1),(0,-1)\},
\qquad
f(z)=0\quad(z\in V(J)\setminus\{x,y\}).
\]
They represent four distinct classes modulo constants.
None is boundary-rooted with boundary $C$:
the two nonneighbors of the vertex with nonzero label
are isolated in the tight graph and lie outside $C$,
since $C$ is a clique.
Adding a constant does not change the tight-edge graph.
Consequently,
\[
M\le87-4=83<84=W_5.
\]
This completes the proof.
\end{proof}

The following lemma gives an elementary observation
about edge contractions.

\begin{lemma}\label{lem:equality-contraction-blocks}
Let $G$ be a $2$-connected graph, let $e=uv\in E(G)$,
and let $H=G/e$, with contracted vertex $q$.
Then the following hold.
\begin{enumerate}[label={\rm (\roman*)}]
\item
The only possible cut vertex of $H$ is $q$.
In particular, every block of $H$ contains $q$.

\item
If $H$ has exactly $k\ge1$ blocks and all of them are
triangles, then $P_e(G)\le4^k$.
\end{enumerate}
\end{lemma}

\begin{proof}
(i) For any vertex $w\ne q$, the graph $H-w=(G-w)/e$ is connected. 
Thus $q$ is the only possible cut vertex of $H$.
If $H$ has more than one block, each block contains a cut
vertex, so every block contains $q$.
The assertion is immediate when $H$ has only one block.

(ii) By (i), the triangular blocks of $H$ have the form
\[
H[\{q,a_i,b_i\}]\cong K_3
\qquad(1\le i\le k).
\]
Set $J_i:=G[\{u,v,a_i,b_i\}]$.
The graphs $J_i$ meet pairwise exactly in the edge $e$,
and their union is $G$.
Since $a_i,b_i$ have no neighbors outside $J_i$
and $uv\in E(J_i)$, the $2$-connectivity of $G$
implies that each $J_i$ is $2$-connected.
Since each $J_i$ has $4$ vertices, it follows that
\[
J_i\cong C_4,\ \text{a diamond},\ \text{or }K_4.
\]
Moreover, $J_i/e\cong K_3$, so in the diamond case
$e$ has exactly one common neighbor.
Therefore Example~\ref{ex:small-Pe} gives
$P_e(J_i)\le4$ in every case.
Applying Lemma~\ref{lem:edge-transfer} repeatedly, we obtain
\[
P_e(G)=\prod_{i=1}^kP_e(J_i)\le4^k.
\]
\end{proof}

\begin{theorem}\label{thm:lhf-upper-equality}
Let $G$ be a connected long-hole-free graph on $n\ge2$ vertices.
Then $F(G)\le W_{n-1}$.
Equality holds if and only if $G=K_2$, or every block of $G$ is a
triangle or a $K_4$, with at most one $K_4$ block.
Equivalently, the equality cases are exactly those listed in
Theorem~\ref{thm:intro-main}.
\end{theorem}

\begin{proof}
The stated graphs are long-hole-free, since every cycle
is contained in a block, and they attain equality by
Proposition~\ref{prop:attainment}.
We prove the upper bound and the necessity of the equality
conditions simultaneously by induction on $n$.
The case $n=2$ is immediate.
Assume $n\ge3$ and that both assertions hold for all smaller
connected long-hole-free graphs.
In all applications of Lemma~\ref{lem:lhf-proper-fiber}
and Corollary~\ref{cor:lhf-local-inductive} below, we take
$N=n$; their smaller-order hypotheses are supplied by
induction.

If $G$ has a cut vertex, let $G_1,\ldots,G_s$ be its blocks
and put $d_i=|V(G_i)|-1$.
By induction, Proposition~\ref{lem:onesum}, and
Lemma~\ref{lem:Wsuper},
\[
F(G)=\prod_i F(G_i)
\le\prod_i W_{d_i}
\le W_{\sum_i d_i}
=W_{n-1}.
\]
Equality forces every block to attain its bound, so induction
makes each block $K_2$, $K_3$, or $K_4$.
Since $s\ge2$, the equality conditions in
Lemma~\ref{lem:Wsuper} exclude $K_2$ blocks and allow at most
one $K_4$ block.
We may therefore assume that $G$ is $2$-connected.

\bigskip

\noindent
{\bf Case 1}
(An edge $e=uv$ has distinct common
neighbors $x,y$){\bf .}
Normalize a facet labeling $h$ counted by $P_e(G)$ by
$h(u)=0$ and $h(v)=1$.
Then $h(x),h(y)\in\{0,1\}$.
For each of the four assignments to these two labels,
take $\{u,v,x,y\}$ as one part and all remaining vertices
as singleton parts, prescribing the four labels on
$\{u,v,x,y\}$.
Every associated facet labeling remains a vertex of the
corresponding fiber.
Since each partition has $n-3$ parts,
Lemma~\ref{lem:lhf-proper-fiber} gives
\[
P_e(G)\le4W_{n-4}.
\]    
By Lemmas~\ref{lem:edge-contraction-state}
and~\ref{lem:lhf-contraction}, induction, and
Lemma~\ref{lem:Wsuper},
\[
\begin{aligned}
F(G)
&=2P_e(G)+E_e(G)\\
&\le 2P_e(G)+Q_e(G)\\
&=2P_e(G)+F(G/e)\\
&\le8W_{n-4}+W_{n-2}
\le W_{n-1}.
\end{aligned}
\]
Suppose that $F(G)=W_{n-1}$.
Then equality holds throughout the preceding inequalities.
By the equality condition in Lemma~\ref{lem:Wsuper},
$n-4$ is even, so $n=2k+2$ for some $k\ge1$.
Moreover, equality in the bounds for $F(G/e)$ and $P_e(G)$
gives
\[
F(G/e)=W_{n-2}=6^k,
\qquad
P_e(G)=4W_{n-4}=4\cdot6^{k-1}.
\]
Since $G/e$ has odd order, induction makes it a $1$-sum
of $k$ triangles.
Lemma~\ref{lem:equality-contraction-blocks} (ii) gives
\[
4\cdot6^{k-1}=P_e(G)\le4^k,
\]
so $k=1$.
Thus $n=4$ and $G/e=K_3$.
The two common neighbors $x,y$ must therefore be adjacent,
and $G=K_4$.

\bigskip

\noindent
{\bf Case 2}
(Every edge has at most one common
neighbor){\bf .}
Then $G$ is diamond-free and $K_4$-free.
\begin{itemize}
    \item 
If $G$ is an atom, take $J=G$ and let $H=C$ be any edge of $G$.
Then $G=H\cup_C J$, where $J$ is $2$-connected and has at least
three vertices.
\item 
If $G$ is not an atom, Proposition~\ref{thm:peripheral-atom-structure}
gives a clique cutset $C$ and a component $D$ ($\ne \emptyset$) of $G-C$
such that $J=G[C\cup D]$ is an atom.
Let $H=G-D$.
Here $H$ is connected since every component of $G-C$
has a neighbor in the clique $C$.
Moreover, $2\le|C|\le3$ since $G$ is $2$-connected
and $K_4$-free.
Then
$G=H\cup_C J$, and $J$ is an atom on $|C \cup D|  \ge 3$ vertices, hence is $2$-connected.
\end{itemize}
By Proposition~\ref{thm:peripheral-atom-structure},
$J$ is bipartite, a triangular prism, or $K_3$.

\bigskip

\noindent
{\bf Case 2.1}
($J$ is bipartite or a triangular prism){\bf .}
Proposition~\ref{prop:atom-attachment}, together with
the induction hypothesis, gives $F(G)<W_{n-1}$.

\bigskip

\noindent
{\bf Case 2.2}
($J=K_3$){\bf .}
If $G=J$, the assertion is already known.
Suppose that $G\ne J$.
Then $C$ is a proper clique
of $J=K_3$. Since $|C|\ge 2$, it follows
that $C=e=uv$ is an edge and $J-C=\{z\}$.
Thus
$G$ is obtained
from $H$ by attaching a triangle ear along $e$.
Since $G\ne J$, the graph $H=G-z$ has at least three vertices.
If $H-w$ were disconnected for some $w\in V(H)$, then
$\{u,v\}\setminus\{w\}$ would lie in one component of $H-w$,
since $uv\in E(H)$. Thus adding $z$ back could not reconnect
$H-w$, contrary to the $2$-connectivity of $G$.
Hence $H$ is $2$-connected.
%
Also, $H\ne K_3$, since that would make $G$ a diamond.
Thus $|V(H)|\ge4$.

By Corollary~\ref{cor:lhf-local-inductive}, $P_e(H)\le W_{n-3}$.
Since $H/e$ is long-hole-free by Lemma~\ref{lem:lhf-contraction}
and has $n-2$ vertices, induction gives $F(H/e)\le W_{n-3}$.
Hence, by Lemmas~\ref{lem:triangle-ear} and~\ref{lem:Wsuper},
\[
F(G)=4P_e(H)+2F(H/e)\le 6W_{n-3}\le W_{n-1}.
\]
If equality held, then
\[
P_e(H)=F(H/e)=W_{n-3}.
\]
The graph $H/e$ is $K_4$-free.
To see this, let $q$ be the vertex obtained by contracting
$e=uv$, and suppose that $H/e$ contains a $K_4$.
Since $H$ is $K_4$-free and contraction does not change
adjacency between vertices outside $\{u,v\}$,
this $K_4$ must contain $q$.
Write its other vertices as $a,b,c$.
Then $a,b,c$ form a triangle in $H$, and each is adjacent
in $H$ to at least one of $u,v$.
Consequently, one of $u,v$ is adjacent to at least two
of $a,b,c$.
After relabeling, suppose that $u$ is adjacent to both
$a$ and $b$.
The edge $ab$ then has two distinct common neighbors,
namely $u$ and $c$, contradicting our assumption.
Since $|V(H/e)|\ge3$, induction now makes $H/e$ a $1$-sum
of $k\ge1$ triangles.
Lemma~\ref{lem:equality-contraction-blocks}~(ii) gives
\[
P_e(H)\le4^k<6^k=F(H/e),
\]
contradicting $P_e(H)=F(H/e)$.
This completes the induction.
\end{proof}

\input{k4minorfree_section_chapter6_profiles_revised_v6}

\input{lastcommentsection_revised}

\end{document}

%% file: intro_flow_revised.tex
\section{Introduction}

For a finite simple connected graph $G$ on $n$ vertices, the symmetric
edge polytope is
\[
  \Pc_G=\operatorname{conv}\{\pm(e_i-e_j):\{i,j\}\in E(G)\}.
\]
Here $e_i$ denotes the standard coordinate vector indexed by vertex $i$.
Symmetric edge polytopes were introduced in the study of Ehrhart
polynomials of graph polytopes by Matsui et al.~\cite{MatsuiEtAl2011}.
Their arithmetic and combinatorial structure, including a complete facet
description, was developed by Higashitani, Jochemko, and
Micha\l{}ek~\cite{HigashitaniJochemkoMichalek2019}.
Subsequent work has emphasized several complementary viewpoints:
metric and algebraic-combinatorial interpretations
\cite{DaliDelucchiMichalek2022}, facet and face subgraphs
\cite{ChenDavisKorchevskaia2023}, Ehrhart and $h^*$-theoretic invariants
\cite{DaliEtAl2023,OhsugiTsuchiya2021}, and facet counts for sparse,
random, and join graphs
\cite{BraunBruegge2023,BraunBrueggeKahle2023,MoriMoriOhsugi2025}.

Write $F(G)$ for the number of facets of $\Pc_G$. We index the
Braun--Bruegge upper bound by dimension and set
$W_0=1$, $W_1=2$, and, for $d\ge2$,
\[
 W_d=
 \begin{cases}
  6^{d/2},& d\text{ even},\\[1mm]
  14\cdot 6^{(d-3)/2},& d\text{ odd}.
 \end{cases}
\]
Since $\dim \Pc_G=n-1$, the upper-bound part of the Braun--Bruegge
conjecture \cite[Conjecture~2]{BraunBruegge2023} is
\[
 F(G)\le W_{n-1}\qquad(n\ge3).
\]
A $1$-sum is obtained by identifying one vertex of each of two otherwise
disjoint graphs, with no additional edges. The proposed extremal graphs
are $1$-sums of triangles when $n$ is odd, and $1$-sums of one copy of
$K_4$ and zero or more triangles when $n$ is even.

The upper bound is also closely related to Nill's conjecture on reflexive
polytopes. In dual form, Nill conjectured that every $d$-dimensional
reflexive polytope has at most $6^{d/2}$ facets, with equality if and only if $d$ is even and the polytope is unimodularly equivalent to the free sum of $d/2$ reflexive hexagons
\cite[Conjecture~5.2]{Nill2005}, 
\cite[Conjecture~1.2]{HofscheierNill2026}. Since the symmetric edge polytope of a
connected graph on $n$ vertices is a reflexive polytope of dimension
$d=n-1$, this applies directly to the present setting. Moreover,
\[
 W_d\le 6^{d/2},
\]
with equality when $d$ is even and strict inequality when $d$ is odd.
The proposed equality cases also coincide in even dimensions, since the symmetric edge polytope of a 1-sum of $d/2$ triangles is unimodularly equivalent to the free sum of $d/2$ reflexive hexagons.
Thus the Braun--Bruegge upper bound may be viewed as a refinement of
Nill's conjectural facet bound within the class of symmetric edge
polytopes. 
Although Hofscheier and Nill~\cite{HofscheierNill2026} have since disproved Nill's conjecture in general, Theorem \ref{thm:intro-main} shows that its facet bound and equality characterization hold for the symmetric edge polytopes of the graph classes considered here.

The lower-bound part of the Braun--Bruegge conjecture predicts
\[
 F(G)\ge L_n,\qquad
 L_n:=2^{\lfloor n/2\rfloor}+2^{\lceil n/2\rceil}-2
 \qquad(n\ge2),
\]
with equality precisely for the balanced complete bipartite graph.

Mori, Mori, and Ohsugi~\cite[Proposition~2.8]{MoriMoriOhsugi2025}
proved this lower bound for bipartite graphs and established both bounds
for join graphs.
A graph is
\emph{long-hole-free} if it has no induced cycle of length at least five.
A \emph{block} is a maximal connected subgraph with no cut vertex. In a connected graph on at least two vertices, every block is either \(K_2\) or \(2\)-connected.
We prove the lower bound for all connected graphs and the upper bound whenever every block is either long-hole-free or \(K_4\)-minor-free.

\begin{theorem}\label{thm:intro-main}
Let $G$ be a connected graph on $n\ge2$ vertices. Then
\[
F(G)\ge L_n,
\]
with equality if and only if
\[
G\cong K_{\lfloor n/2\rfloor,\lceil n/2\rceil}.
\]
If each block of $G$ is either long-hole-free or $K_4$-minor-free, then
\[
F(G)\le W_{n-1}.
\]
Equality holds precisely in the following cases:
\begin{enumerate}[label={\rm (\roman*)}]
\item $n=2$ and $G=K_2$;
\item $n\ge3$ is odd and $G$ is a $1$-sum of triangles;
\item $n\ge4$ is even and $G$ is a $1$-sum of one copy of $K_4$
and zero or more triangles.
\end{enumerate}
\end{theorem}

As immediate applications of Theorem~\ref{thm:intro-main}, the upper
bound holds for connected weakly chordal, quasi-triangulated, chordal,
and co-chordal graphs, since all these classes are long-hole-free.

Recall that a graph is \emph{chordal} if it has no induced cycle of
length at least four, and \emph{co-chordal} if its complement is chordal.
A graph is \emph{weakly chordal} if neither the graph nor its complement
has an induced cycle of length at least five; see Hayward~\cite{Hayward1985}.
A vertex is \emph{simplicial} if its neighbors form a clique, and
\emph{co-simplicial} if it is simplicial in the complement.
A graph is \emph{quasi-triangulated} if every nonempty induced subgraph
has a simplicial or a co-simplicial vertex,
see, e.g., \cite{EschenHoangSritharan2024}.
Indeed, an induced cycle of length at least five has
neither a simplicial nor a co-simplicial vertex.
Hence every quasi-triangulated graph is long-hole-free.
Moreover, chordal and co-chordal graphs are
quasi-triangulated.

The lower-bound proof uses a covering of the nonempty cuts by the
inclusion-maximal cuts, together with explicit families of facet
labelings associated with each maximal cut. A simple monotonicity
argument then gives the lower bound and excludes equality for
nonbipartite graphs. The bipartite equality case follows from
\cite[Proposition~2.8]{MoriMoriOhsugi2025}.

For the upper bounds, we use the Lipschitz-polytope interpretation
of symmetric edge polytopes. If $d_G$ is the shortest-path metric of
$G$, then $\Pc_G$ is the
Kantorovich--Rubinstein polytope of $(V(G),d_G)$, and its polar is the
graph-metric Lipschitz polytope.
See \cite{DaliDelucchiMichalek2022}. 
The dual pair of
Kantorovich--Rubinstein and Lipschitz polytopes for finite metric spaces
has been studied more generally by Vershik~\cite{Vershik2015} and by
Gordon and Petrov~\cite{GordonPetrov2017}. We recall the graph-metric
specialization explicitly in Section~\ref{sec:prelim}. Thus the
facet-counting problem may equivalently be viewed as a problem about
vertices of a Lipschitz polytope.

For the long-hole-free upper bound and its equality cases,
we induct on the number of vertices.
Multiplicativity over $1$-sums reduces the proof to
$2$-connected graphs.
The main technical ingredient is a uniform vertex bound
for connected-partition fibers of the Lipschitz polytope
under a smaller-order upper-bound hypothesis.
This estimate handles edges with two common neighbors,
leaving the diamond-free, $K_4$-free case.

We then use the clique-separator structure of these
long-hole-free graphs.
The resulting atoms are triangles, bipartite graphs,
or triangular prisms.
For bipartite and prism atoms, we count boundary-rooted
labeling classes and apply the fiber estimate to obtain
a strict upper bound.
Triangle attachments are handled by a retained-edge
identity and the local fiber bound.
The equality cases follow from the induction hypothesis
and an analysis of edge contractions.

Once the upper bound has been established, the same fiber estimate
gives a uniform bound for all
connected-partition fibers and a local bound for the number
of facets containing a fixed vertex $e_y-e_x$ corresponding
to an oriented edge $x\to y$.

The $K_4$-minor-free result is proved by a different method. Every
$2$-connected $K_4$-minor-free graph is series-parallel after suitable
terminals are chosen. For a two-terminal graph, we keep track of two
counting sequences indexed by the difference of the terminal labels:
connected tight-edge labelings and labelings whose tight-edge graph has
two components separating the terminals. Their series and parallel
composition rules yield the required Braun--Bruegge upper bound. 
In fact, the argument proves a stronger sharp bound and determines
its equality case for graphs of odd order
(Theorem~\ref{thm:kfour-main}).
Combining these two results blockwise, using multiplicativity over
$1$-sums and $W_aW_b\le W_{a+b}$, yields the upper-bound part of
Theorem~\ref{thm:intro-main}, including its equality characterization.

This paper is organized as follows.
Section~\ref{sec:lower} recalls the facet-labeling model and proves the
general lower bound and its equality characterization.
Section~\ref{sec:prelim} develops the Lipschitz viewpoint,
two-terminal profiles, and retained-edge identities used for the
upper bounds.
Section~\ref{sec:fibers} develops the connected-partition fiber method
and the local estimates used in the induction.
Section~\ref{sec:atoms} proves the long-hole-free upper bound and
characterizes equality.
Section~\ref{sec:kfour} proves a stronger sharp upper bound for
$K_4$-minor-free graphs by means of two-terminal profiles and
series-parallel composition.
Finally, Section~\ref{last_sec} extends the upper bound to additional
graph classes and examines the scope and limitations of
the connected-partition fiber method.

\subsection*{Acknowledgment}
This work was supported by 
JSPS KAKENHI 24K00534, 26K16970 and 26K17026.

\subsection*{Declaration on the Use of Generative AI} OpenAI's ChatGPT was used to assist with the exploration of proof strategies, English-language editing, and \LaTeX{} formatting. All mathematical arguments and references were independently verified by the authors, who take full responsibility for the content of this paper.

%% file: fig_profile_composition.tex
\begin{figure}[htbp]
\centering
\begin{tikzpicture}[x=.93cm,y=.93cm,font=\small,
  bbvertex/.style={circle,fill=black,inner sep=1.5pt},
  bbcomponent/.style={fill=black!8,draw=black!40,
    line width=.35pt,rounded corners=6pt},
  bbtight/.style={line width=1pt,line cap=round}]

  \begin{scope}
    \node at (2,1.0) {(a) Series: $(S,C)$};
    \path[bbcomponent] (-.18,-.21) rectangle (.78,.21);
    \path[bbcomponent] (1.22,-.21) rectangle (4.18,.21);
    \draw[bbtight] (0,0)--(.6,0);
    \draw[bbtight] (1.4,0)--(2,0)--(4,0);
    \foreach \u in {0,.6,1.4,2,4}
      \node[bbvertex] at (\u,0) {};
    \node[above] at (0,.15) {$x$};
    \node[above] at (2,.15) {$z$};
    \node[above] at (4,.15) {$y$};
    \node[below] at (0,-.17) {$0$};
    \node[below] at (2,-.17) {$k$};
    \node[below] at (4,-.17) {$t$};
    \node at (1,-.75) {$A_1:S$};
    \node at (3,-.75) {$A_2:C$};
    \node at (1,-1.1) {$(k)$};
    \node at (3,-1.1) {$(t-k)$};
    \node at (2,-1.65) {$S$: two components};
  \end{scope}

  \begin{scope}[xshift=6.1cm]
    \node at (2,1.0) {(b) Series: $(S,S)$};
    \path[bbcomponent] (-.18,-.21) rectangle (.78,.21);
    \path[bbcomponent] (1.22,-.21) rectangle (2.78,.21);
    \path[bbcomponent] (3.22,-.21) rectangle (4.18,.21);
    \draw[bbtight] (0,0)--(.6,0);
    \draw[bbtight] (1.4,0)--(2.6,0);
    \draw[bbtight] (3.4,0)--(4,0);
    \foreach \u in {0,.6,1.4,2,2.6,3.4,4}
      \node[bbvertex] at (\u,0) {};
    \node[above] at (0,.15) {$x$};
    \node[above] at (2,.15) {$z$};
    \node[above] at (4,.15) {$y$};
    \node[below] at (0,-.17) {$0$};
    \node[below] at (2,-.17) {$k$};
    \node[below] at (4,-.17) {$t$};
    \node at (1,-.75) {$A_1:S$};
    \node at (3,-.75) {$A_2:S$};
    \node at (1,-1.1) {$(k)$};
    \node at (3,-1.1) {$(t-k)$};
    \node at (2,-1.65) {Three components: excluded};
  \end{scope}

  \begin{scope}[yshift=-4.3cm]
    \node at (2,1.6) {(c) Parallel: $(S,C)$};
    \path[bbcomponent] (-.19,-.87) rectangle (4.19,.87);
    \draw[bbtight] (0,0)--(.65,.65)--(1.0,.65);
    \draw[bbtight] (3.0,.65)--(3.35,.65)--(4,0);
    \draw[bbtight] (0,0)--(.65,-.65)--(3.35,-.65)--(4,0);
    \node[bbvertex,label=left:$x$] at (0,0) {};
    \node[bbvertex,label=right:$y$] at (4,0) {};
    \node[bbvertex] at (1,.65) {};
    \node[bbvertex] at (3,.65) {};
    \node at (0,-.4) {$0$};
    \node at (4,-.4) {$t$};
    \node at (2,1.0) {$A_1:S\ (t)$};
    \node at (2,-1.05) {$A_2:C\ (t)$};
    \node at (2,-1.6) {$C$: one component};
  \end{scope}

  \begin{scope}[xshift=6.1cm,yshift=-4.3cm]
    \node at (2,1.6) {(d) Parallel: $(S,S)$};
    \path[bbcomponent] (-.19,-.87) rectangle (1.17,.87);
    \path[bbcomponent] (2.83,-.87) rectangle (4.19,.87);
    \draw[bbtight] (0,0)--(.65,.65)--(1,.65);
    \draw[bbtight] (3,.65)--(3.35,.65)--(4,0);
    \draw[bbtight] (0,0)--(.65,-.65)--(1,-.65);
    \draw[bbtight] (3,-.65)--(3.35,-.65)--(4,0);
    \node[bbvertex,label=left:$x$] at (0,0) {};
    \node[bbvertex,label=right:$y$] at (4,0) {};
    \foreach \xx in {1,3}
      \foreach \yy in {-.65,.65}
        \node[bbvertex] at (\xx,\yy) {};
    \node at (0,-.4) {$0$};
    \node at (4,-.4) {$t$};
    \node at (2,1.0) {$A_1:S\ (t)$};
    \node at (2,-1.05) {$A_2:S\ (t)$};
    \node at (2,-1.6) {$S$: two components};
  \end{scope}
\end{tikzpicture}
\caption{Tight components under series and parallel composition.}
\label{fig:bb-profile-composition}
\end{figure}
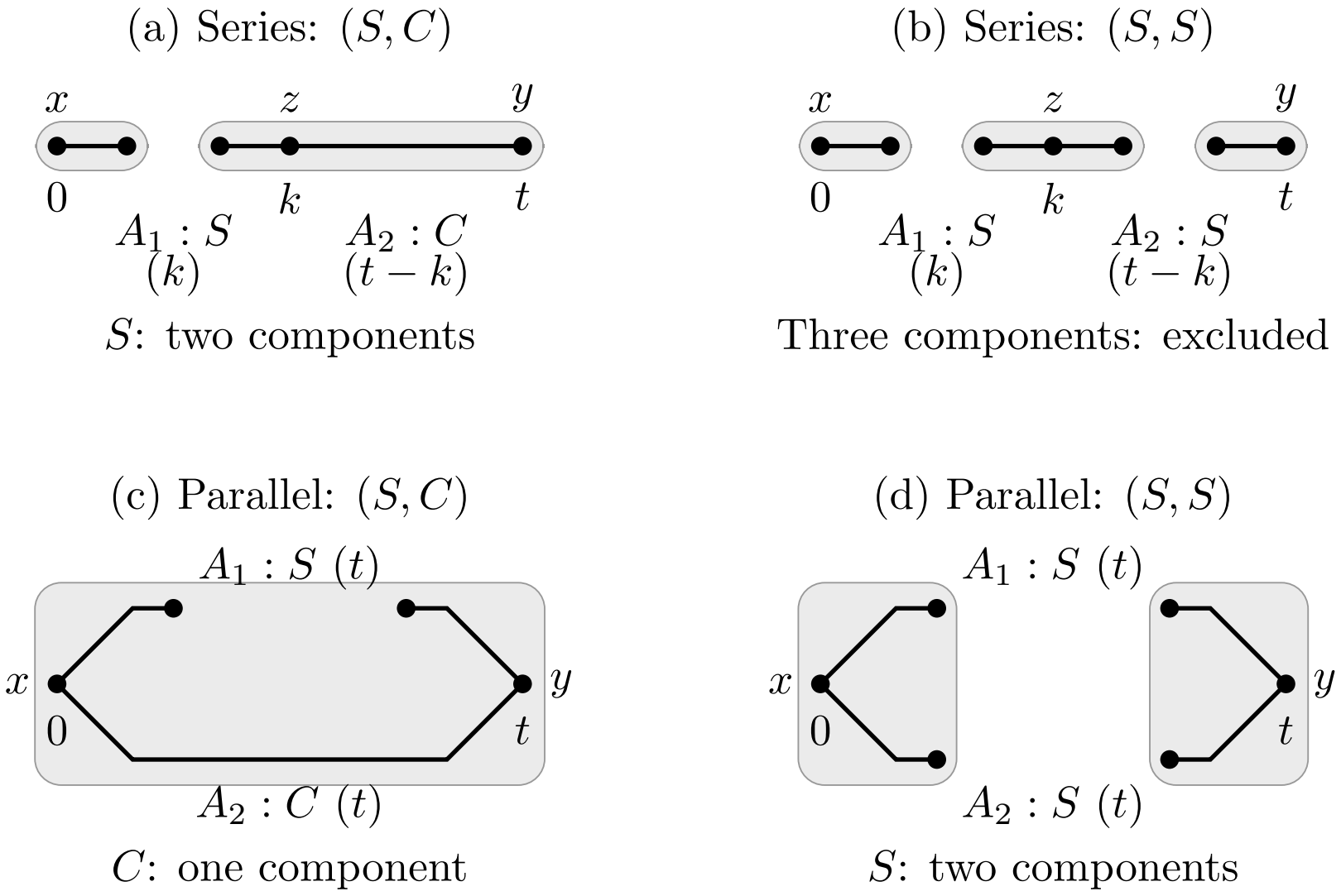

%% file: fig_cycle_lifting.tex
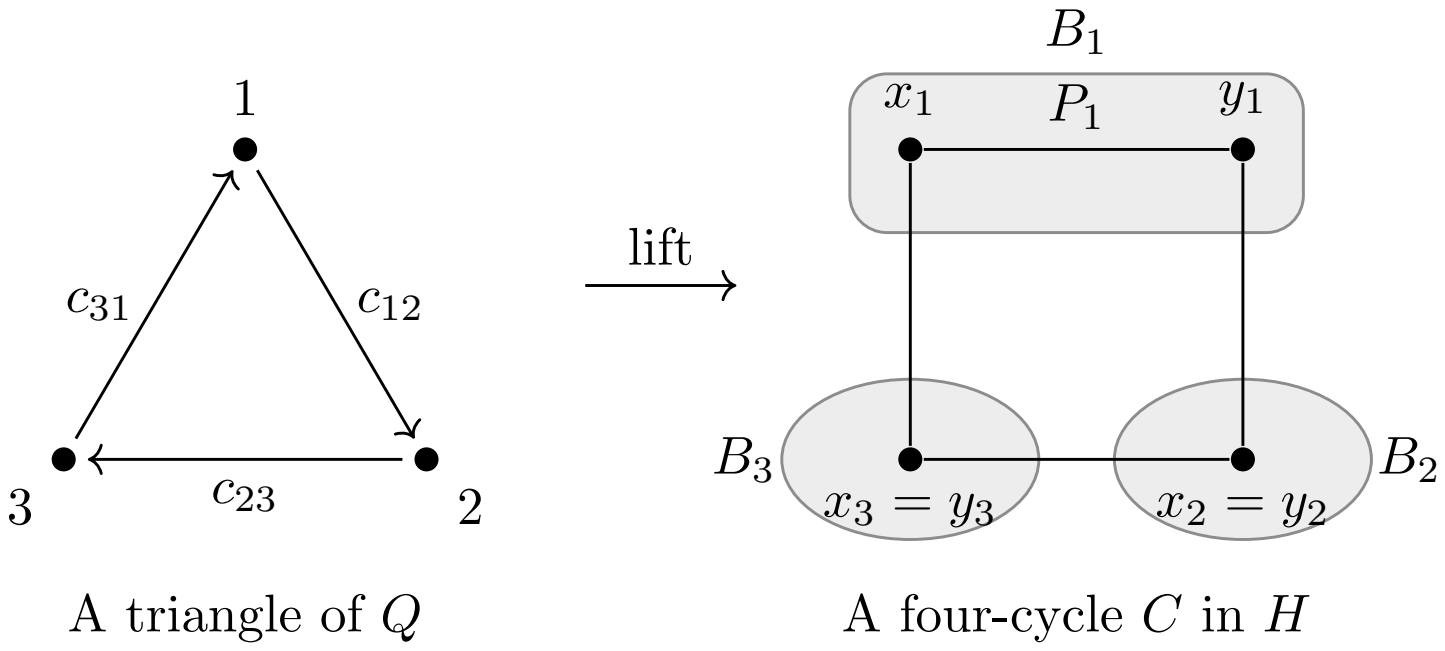
\begin{figure}[htbp]
\centering
\begin{tikzpicture}[x=1cm,y=1cm,font=\small,
  bbvertex/.style={circle,fill=black,inner sep=1.6pt},
  every path/.style={line width=.55pt}]
  \node[bbvertex,label=above:$1$] (q1) at (1.8,1.2) {};
  \node[bbvertex,label=below right:$2$] (q2) at (3,-.85) {};
  \node[bbvertex,label=below left:$3$] (q3) at (.6,-.85) {};
  \draw[->,shorten <=2pt,shorten >=2pt]
    (q1) -- node[right] {$c_{12}$} (q2);
  \draw[->,shorten <=2pt,shorten >=2pt]
    (q2) -- node[below] {$c_{23}$} (q3);
  \draw[->,shorten <=2pt,shorten >=2pt]
    (q3) -- node[left] {$c_{31}$} (q1);
  \node at (1.8,-1.9) {A triangle of $Q$};

  \draw[->] (4.05,.3) -- node[above] {lift} (5.05,.3);

  \filldraw[fill=black!7,draw=black!45,rounded corners=7pt]
    (5.8,.65) rectangle (8.8,1.7);
  \filldraw[fill=black!7,draw=black!45]
    (8.4,-.85) ellipse [x radius=.85,y radius=.53];
  \filldraw[fill=black!7,draw=black!45]
    (6.2,-.85) ellipse [x radius=.85,y radius=.53];
  \node at (7.3,1.98) {$B_1$};
  \node at (9.5,-.85) {$B_2$};
  \node at (5.1,-.85) {$B_3$};
  \node[bbvertex,label=above:$x_1$] (x1) at (6.2,1.2) {};
  \node[bbvertex,label=above:$y_1$] (y1) at (8.4,1.2) {};
  \node[bbvertex,label=below:{$x_2=y_2$}] (x2) at (8.4,-.85) {};
  \node[bbvertex,label=below:{$x_3=y_3$}] (x3) at (6.2,-.85) {};
  \draw (x1) -- node[above] {$P_1$} (y1);
  \draw (y1) -- (x2) -- (x3) -- (x1);
  \node at (7.3,-1.9) {A four-cycle $C$ in $H$};
\end{tikzpicture}
\caption{Lifting a triangle of $Q$ to a four-cycle of $H$.}
\label{fig:bb-cycle-lifting}
\end{figure}

%% file: fig_cycle_chord_splitting.tex

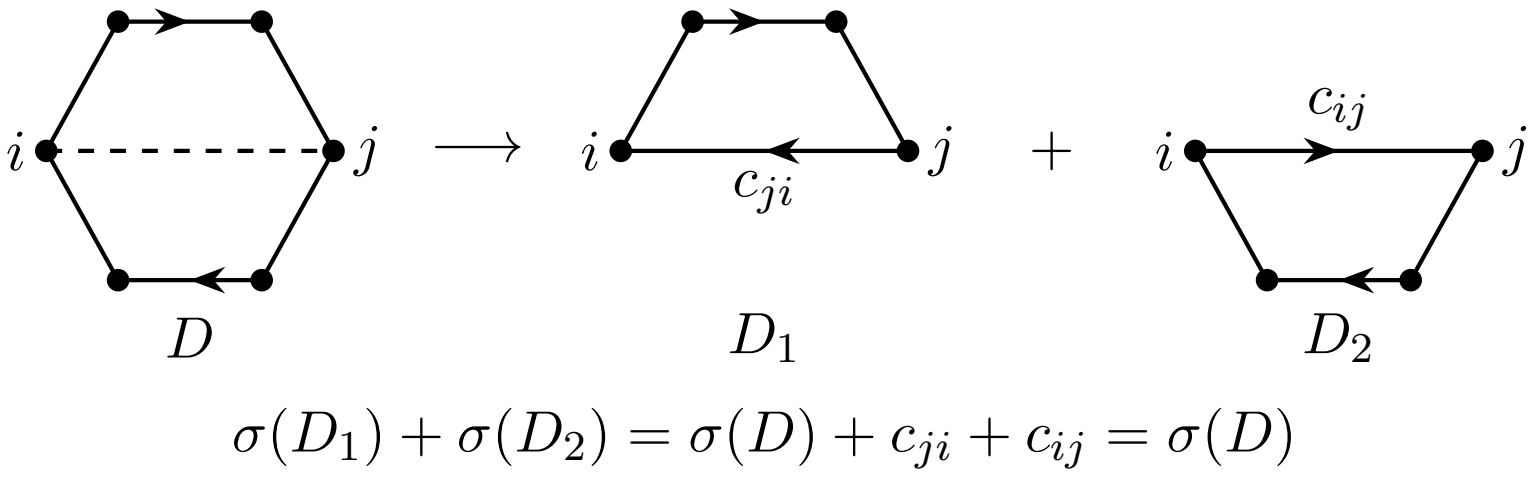
\begin{figure}[htbp]
\centering
\begin{tikzpicture}[
  scale=.95,
  vertex/.style={circle,fill=black,inner sep=1.5pt},
  flow/.style={thick,postaction={decorate},
    decoration={markings,mark=at position .5 with {\arrow{Stealth}}}},
  chord/.style={flow}
]
\begin{scope}
  \coordinate (i) at (0,0);
  \coordinate (j) at (2,0);
  \coordinate (u) at (.5,.9);
  \coordinate (w) at (1.5,.9);
  \coordinate (s) at (1.5,-.9);
  \coordinate (t) at (.5,-.9);
  \draw[flow] (i)--(u)--(w)--(j);
  \draw[flow] (j)--(s)--(t)--(i);
  \draw[thick,dashed] (i)--(j);
  \foreach \x in {i,j,u,w,s,t} \node[vertex] at (\x) {};
  \node[left] at (i) {$i$};
  \node[right] at (j) {$j$};
  \node at (1,-1.3) {$D$};
\end{scope}

\node at (3,0) {$\longrightarrow$};

\begin{scope}[xshift=4cm]
  \coordinate (i) at (0,0);
  \coordinate (j) at (2,0);
  \coordinate (u) at (.5,.9);
  \coordinate (w) at (1.5,.9);
  \draw[flow] (i)--(u)--(w)--(j);
  \draw[chord] (j)--(i);
  \foreach \x in {i,j,u,w} \node[vertex] at (\x) {};
  \node[left] at (i) {$i$};
  \node[right] at (j) {$j$};
  \node[below] at (1,0) {$c_{ji}$};
  \node at (1,-1.3) {$D_1$};
\end{scope}

\node at (7,0) {$+$};

\begin{scope}[xshift=8cm]
  \coordinate (i) at (0,0);
  \coordinate (j) at (2,0);
  \coordinate (s) at (1.5,-.9);
  \coordinate (t) at (.5,-.9);
  \draw[flow] (j)--(s)--(t)--(i);
  \draw[chord] (i)--(j);
  \foreach \x in {i,j,s,t} \node[vertex] at (\x) {};
  \node[left] at (i) {$i$};
  \node[right] at (j) {$j$};
  \node[above] at (1,0) {$c_{ij}$};
  \node at (1,-1.3) {$D_2$};
\end{scope}

\node at (5,-2) {
  $\sigma(D_1)+\sigma(D_2)
    =\sigma(D)+c_{ji}+c_{ij}
    =\sigma(D)$};
\end{tikzpicture}
\caption{Splitting an oriented cycle along a chord.}
\label{fig:cycle-chord-splitting}
\end{figure}

%% file: k4minorfree_section_chapter6_profiles_revised_v6.tex
\section{The class of \texorpdfstring{$K_4$-minor-free graphs}{K4-minor-free graphs}}
\label{sec:kfour}

We now prove a stronger sharp upper bound for the minor-closed class
of $K_4$-minor-free graphs, without assuming long-hole-freeness.
For $d\ge0$, set
\begin{equation}\label{eq:kfour-B}
 B_d=
 \begin{cases}
  6^{d/2},&d\text{ even},\\
  2\cdot6^{(d-1)/2},&d\text{ odd}.
 \end{cases}
\end{equation}
Thus $B_d=W_d$ for even $d$ and for $d=1$, whereas
$B_d=\frac67W_d$ for odd $d\ge3$.

\begin{theorem}\label{thm:kfour-main}
Let $G$ be a connected $K_4$-minor-free graph on $n\ge2$ vertices.
Then $F(G)\le B_{n-1}$.
\begin{itemize}
    \item 
If $n$ is odd, equality holds if and only if $G$ is a
$1$-sum of $(n-1)/2$ triangles.
\item
If $n$ is even, the bound is attained by a $1$-sum of
$(n-2)/2$ triangles and one edge.
\end{itemize}
\end{theorem}

In particular, the Braun--Bruegge upper bound holds for all connected
$K_4$-minor-free graphs. 
The proof keeps track of two counting sequences $C_H$ and $S_H$
indexed by the label difference between specified terminals.
Their series and parallel composition rules preserve comparison classes
built from path profiles of all lengths and profiles with zero second
coordinate. 

\subsection{Normalized two-terminal profiles}
Let $H$ be a two-terminal graph.
We use the profiles $U_H=(C_H,S_H)$ and the operations $\Sigma,\Pi$
from Subsection~\ref{subsec:two-terminal-profiles}.
Let $d_H=|V(H)|-1$.
Define the \emph{normalized profile}
by 
\[
\widehat U_H=6^{-\lfloor d_H/2\rfloor}U_H.
\]
Write
$\widehat U_H=(\widehat C_H,\widehat S_H)$.
We assign to $\widehat U_H$ the \textit{parity} $\varepsilon_H\in\{0,1\}$ defined by
\[
\varepsilon_H:=d_H\bmod2.
\]
Since $F(H)=\sum_{t\in\mathbb Z}C_H(t)$,
the desired bound \(F(H)\le B_{d_H}\) is equivalent to
\[
\sum_{t\in\mathbb Z}\widehat C_H(t)
\le \varepsilon_H +1.
\]
Thus it suffices to control the total mass of the first coordinate of
the normalized profile.
For nonnegative, finitely supported profiles $U,V$
equipped with parities $p,q\in\{0,1\}$, define
\[
 U\star V=
 \begin{cases}
  \frac16\Sigma(U,V),&p=q=1,\\
  \Sigma(U,V),&\text{otherwise},
 \end{cases}
 \qquad
 U\diamond V=
 \begin{cases}
  6\Pi(U,V),&p=q=0,\\
  \Pi(U,V),&\text{otherwise}.
 \end{cases}
\]
Their output parities are $p+q\bmod2$ and $p+q-1\bmod2$,
respectively.

\begin{lemma}\label{lem:kfour-normalized-composition}
For two-terminal graphs $A$ and $B$, we have
\[
 \widehat U_{A\circ B}
 =\widehat U_A\star\widehat U_B,
 \qquad
 \widehat U_{A\parallel B}
 =\widehat U_A\diamond\widehat U_B.
\]
\end{lemma}

\begin{proof}
Write $d_A=2a+p$ and $d_B=2b+q$, where
$a,b\in\mathbb Z_{\ge0}$ and $p,q\in\{0,1\}$.
Thus
\[
 U_A=6^a\widehat U_A,\qquad U_B=6^b\widehat U_B.
\]
By bilinearity, the scalar factors $6^a$ and $6^b$
can be pulled out of either operation:
\[
\Sigma(6^aU,6^bV)=6^{a+b}\Sigma(U,V),
\qquad
\Pi(6^aU,6^bV)=6^{a+b}\Pi(U,V).
\]
On the other hand, the normalization of the resulting graph
depends on its number of vertices.

For series composition, $d_{A\circ B}=d_A+d_B$, so
\[
 \left\lfloor\frac{d_{A\circ B}}2\right\rfloor
 =a+b+\left\lfloor\frac{p+q}{2}\right\rfloor.
\]
Consequently, Lemma~\ref{lem:kfour-composition} gives
\[
 \widehat U_{A\circ B}
 =6^{-\lfloor d_{A\circ B}/2\rfloor}\Sigma(U_A,U_B)
 =6^{-\lfloor(p+q)/2\rfloor}
   \Sigma(\widehat U_A,\widehat U_B).
\]
Here $\lfloor(p+q)/2\rfloor$ equals $1$ when $p=q=1$
and $0$ otherwise. Thus the additional factor is $1/6$
exactly when both input parities are odd.

For parallel composition, $d_{A\parallel B}=d_A+d_B-1$, so
\[
 \left\lfloor\frac{d_{A\parallel B}}2\right\rfloor
 =a+b+\left\lfloor\frac{p+q-1}{2}\right\rfloor.
\]
Similarly,
\[
 \widehat U_{A\parallel B}
 =6^{-\lfloor d_{A\parallel B}/2\rfloor}\Pi(U_A,U_B)
 =6^{-\lfloor(p+q-1)/2\rfloor}
   \Pi(\widehat U_A,\widehat U_B).
\]
If $p=q=0$, then $\lfloor(p+q-1)/2\rfloor
=\lfloor-1/2\rfloor=-1$, giving an additional factor $6$.
In all other cases this floor is $0$, giving factor $1$.
These factors are precisely those in the definitions of
$\star$ and $\diamond$.
\end{proof}

These operations apply to formal profiles, whether or not they
arise from graphs. With parity regarded as part of the data,
both operations are commutative and associative.

\subsection{A family of dominating profiles}

We identify a finitely supported sequence $a:\mathbb Z\to\mathbb R_{\ge0}$
with the Laurent polynomial $a(z)=\sum_k a(k)z^k$.
Multiplication by $z^h$ shifts the sequence by $h$, and ordinary
polynomial multiplication corresponds to convolution. We retain
$\odot$ for coefficientwise multiplication and interpret inequalities
between profiles coefficientwise in both coordinates.

For coefficient sums we use the notation
\[
 \lVert a\rVert_1:=\sum_{k\in\mathbb Z}a(k).
\]
Thus $\lVert a\rVert_1$ is the value of $a(z)$ at $z=1$.
Throughout this section, write $b=1+z^2$.

\begin{example}\label{ex:kfour-path-profile}
Let $P_m$ be the path $v_0v_1\cdots v_m$ with terminals $v_0,v_m$,
where $m\ge1$, and normalize $f(v_0)=0$.
For a labeling counted by $C_{P_m}$, every edge is tight, so every
increment $f(v_i)-f(v_{i-1})$ is $-1$ or $1$.
For a labeling counted by $S_{P_m}$, exactly one edge is nontight:
its increment is $0$, while the other $m-1$ increments are $-1$
or $1$. There are $m$ choices for the nontight edge. Consequently,
\[
 C_{P_m}(z)=(z^{-1}+z)^m,\qquad
 S_{P_m}(z)=m(z^{-1}+z)^{m-1}.
\]
Recall that we write $b=1+z^2$.
Using $d_{P_m}=m$, define
\[
 \mathbf p_m:=\frac{(b^m,mzb^{m-1})}{6^{\lfloor m/2\rfloor}}.
\]
Then $\widehat U_{P_m}=z^{-m}\mathbf p_m$, and hence $\mathbf p_m$ is
an integer translate of the normalized path profile.

\end{example}

We use the path profiles $\mathbf p_m$ for all $m\ge1$.
Assign parity $m\bmod2$ to $\mathbf p_m$, and define the auxiliary
profile
\begin{equation}\label{eq:kfour-generators}
 \mathbf a:=\frac13\mathbf p_1
 =\left(\frac{1+z^2}{3},\frac z3\right),
\end{equation}
to which we assign parity $0$.
The profile $\mathbf a$ is an integer translate of the normalized
profile of the graph $H$ with
$V(H)=\{x,y,w\}$ and $E(H)=\{xy,xw\}$, with ordered terminals $x,y$.
Indeed, normalizing $f(x)=0$, connectedness of the tight graph
requires $f(y),f(w)\in\{-1,1\}$, whereas exactly two tight components
separating $x$ and $y$ occur precisely when
$f(y)=0$ and $f(w)\in\{-1,1\}$. Thus
\[
 C_H(z)=2(z^{-1}+z),\qquad S_H(z)=2,
 \qquad
 \widehat U_H
 =\frac16\bigl(2(z^{-1}+z),2\bigr)
 =z^{-1}\mathbf a.
\]
Since $d_H=2$, its parity is $0$, as assigned above.

For $p\in\{0,1\}$, let $\mathcal E_p$ be the set of profiles
$(h,0)$ such that $h$ is a finitely supported nonnegative sequence,
identified with its Laurent polynomial, and
\begin{align} \label{defining_bounds}
 \lVert h\rVert_1\le p+1,\qquad \max_i h(i)\le A_p,
 \qquad
\mbox{ where }
 A_0=\frac13 \mbox{ and } A_1=1.
\end{align}
We give every member of $\mathcal E_p$ parity $p$, and put
\[
 \mathcal G_0
 =\mathcal E_0\cup\{\mathbf a\}
   \cup\{\mathbf p_{2k}:k\ge1\},
 \qquad
 \mathcal G_1
 =\mathcal E_1\cup\{\mathbf p_{2k+1}:k\ge0\}.
\]

We now introduce two comparison classes $\mathcal K_0$ and
$\mathcal K_1$, one for each parity. Membership does not require
realization by a graph.
For profiles $U=(c_U,s_U)$ and $V=(c_V,s_V)$,
we write $U\le V$ if
\[
c_U(t)\le c_V(t)
\quad\text{and}\quad
s_U(t)\le s_V(t)
\qquad(t\in\mathbb Z).
\]

\begin{definition}\label{def:kfour-classes}
For $p\in\{0,1\}$, let $\mathcal K_p$ consist of all nonnegative,
finitely supported profiles $U$ such that there exist an integer
$N\ge1$, generators $G_1,\ldots,G_N\in\mathcal G_p$, integers
$h_1,\ldots,h_N$, and nonnegative real numbers
$\lambda_1,\ldots,\lambda_N$ satisfying
\begin{equation}\label{eq:kfour-hull}
 U\le\sum_{i=1}^N\lambda_i z^{h_i}G_i,
 \qquad \sum_{i=1}^N\lambda_i\le1.
\end{equation}
\end{definition}

Although $\mathcal G_p$ is infinite, every dominating expression
in~\eqref{eq:kfour-hull} uses only finitely many generators.
The following binomial estimate will be used both to bound their
coefficients and to prove parallel closure.

\begin{lemma}\label{lem:kfour-binomial}
For every integer $m\ge1$, we have
\begin{equation}\label{eq:kfour-binomial}
 T_m:=m\binom{m-1}{\lfloor(m-1)/2\rfloor}\le B_{m-1}.
\end{equation}
\end{lemma}

\begin{proof}
Put $R_m=T_m/6^{\lfloor(m-1)/2\rfloor}$.
Since $R_1=1$ and
\[
 \frac{R_{2k+3}}{R_{2k+1}}
 =\frac{2k+3}{6(2k+1)}
   \frac{\binom{2k+2}{k+1}}{\binom{2k}{k}}
 =\frac{2k+3}{6(2k+1)}
   \frac{(2k+2)(2k+1)}{(k+1)^2}
 =\frac{2k+3}{3(k+1)}\le1\qquad(k\ge0),
\]
we have $R_m\le1$ for odd $m$.
For $k\ge1$, the identity
\[
 T_{2k}
 =2k\binom{2k-1}{k-1}
 =2(2k-1)\binom{2k-2}{k-1}
 =2T_{2k-1}
\]
gives $R_{2k}=2R_{2k-1}\le2$.
By~\eqref{eq:kfour-B}, these are precisely the asserted bounds.
\end{proof}

\begin{lemma}\label{lem:Kp-mass-bound}
Let $p\in\{0,1\}$ and $U=(c,s)\in\mathcal K_p$. Then
\begin{equation}\label{eq:kfour-pointwise}
 \lVert c\rVert_1\le p+1,\qquad
 \max_i\bigl(c(i)+s(i)\bigr)\le A_p, \qquad
\mbox{ where }
 A_0=\frac13 \mbox{ and } A_1=1.
\end{equation}
In particular, if $H$ is a two-terminal graph with
$d_H=|V(H)|-1$ and
$\widehat U_H\in\mathcal K_{d_H\bmod2}$, then
$F(H)\le B_{d_H}$.
\end{lemma}

\begin{proof}
Write $\mathbf p_m=(c_m,s_m)$.
Their first-coordinate coefficient sums are
\[
 \lVert c_m\rVert_1=\frac{2^m}{6^{\lfloor \frac m 2\rfloor}}
 =\begin{cases}
   (\frac{2}{3})^{\frac{m}{2}},&m\text{ even},\\
   2 \cdot (\frac{2}{3})^{\frac{m-1}{2}},&m\text{ odd}.
  \end{cases}
\]
These sums are at most $2/3$ for even $m$ and at most $2$
for odd $m$.
The supports of $c_m$ and $s_m$ lie on even and odd positions,
respectively. By Lemma~\ref{lem:kfour-binomial},
\[
 \beta_m:=\max_i s_m(i)
 =\frac{T_m}{6^{\lfloor m/2\rfloor}}
 \le\frac{B_{m-1}}{6^{\lfloor m/2\rfloor}}
 =A_{m\bmod2}.
\]
For $m\ge2$, the identity $(z+z^{-1})s_m(z)=mc_m(z)$ gives
\[
 \max_i c_m(i)\le\frac{2\beta_m}{m}\le\beta_m.
\]
For $m=1$, both maxima equal $1$.
Consequently,
\[
 \max_i\bigl(c_m(i)+s_m(i)\bigr)\le A_{m\bmod2}.
\]
The profile $\mathbf a$ has first-coordinate coefficient sum $2/3$
and largest coefficient in the sum of its coordinates equal to
$1/3$. The members of $\mathcal E_p$ satisfy the required bounds by
definition. Integer translations, convex combinations, and
coefficientwise domination preserve both bounds, proving
\eqref{eq:kfour-pointwise}.

Finally, applying the coefficient-sum bound to
$\widehat U_H=6^{-\lfloor d_H/2\rfloor}(C_H,S_H)$
and using~\eqref{eq:kfour-total} gives $F(H)\le B_{d_H}$.
\end{proof}

Both $\mathcal K_0$ and $\mathcal K_1$ are convex and contain $0$.
The following closure properties will be used repeatedly.

\begin{lemma}\label{lem:kfour-basic-closure}
Let $p\in\{0,1\}$.
\begin{enumerate}[label={\rm (\roman*)}]
\item If $0\le V\le U$ and $U\in\mathcal K_p$, then
$V\in\mathcal K_p$.

\item If $U\in\mathcal K_p$ and $h\in\mathbb Z$, then
$z^hU\in\mathcal K_p$.

\item If $U\in\mathcal K_p$ and
$a(z)=\sum_{h\in\mathbb Z}a_hz^h$
is a nonnegative Laurent polynomial satisfying $\lVert a\rVert_1\le1$, then
$a(z)U\in\mathcal K_p$.
\end{enumerate}
\end{lemma}

\begin{proof}
Parts~{\rm (i)} and~{\rm (ii)} follow directly from
Definition~\ref{def:kfour-classes}.
For~{\rm (iii)}, by~{\rm (ii)}, each translate $z^hU$ belongs to
$\mathcal K_p$. Since $a_h\ge0$ and
\[
 \sum_h a_h=\lVert a\rVert_1\le1,
\]
we may write
\[
 a(z)U=\sum_h a_h(z^hU)+(1-\lVert a\rVert_1)\,0.
\]
Thus $a(z)U$ is a convex combination of elements of
$\mathcal K_p$, and hence belongs to $\mathcal K_p$.
\end{proof}

The next lemma relates the two comparison classes by changing
the assigned parity. 
In the following inclusions, the target
class specifies the new parity.

\begin{lemma}\label{lem:kfour-parity}
We have
$2\mathcal K_0\subseteq\mathcal K_1$ and 
$\frac13\mathcal K_1\subseteq\mathcal K_0$.
\end{lemma}

\begin{proof}
It suffices to check the generators, since scalar multiplication
commutes with translation and preserves coefficientwise inequalities.
For profiles with zero second coordinate,
the bounds in~\eqref{defining_bounds} give
$2\mathcal E_0\subseteq\mathcal E_1$ and
$\mathcal E_1/3\subseteq\mathcal E_0$.
Also $2\mathbf a=(2/3)\mathbf p_1\in\mathcal K_1$.

The key identity is
\begin{equation}\label{eq:kfour-key}
 \frac16\mathbf p_1+\frac13\mathbf p_3-\mathbf p_2
 =\left(\frac{1+z^6}{18},\frac{z^5}{6}\right)\ge0.
\end{equation}
The path-profile formula gives
$\mathbf p_r\star\mathbf p_s=\mathbf p_{r+s}$ for all $r,s\ge1$.
Multiplying the inequality in~\eqref{eq:kfour-key} by two gives
$2\mathbf p_2\le\frac13\mathbf p_1+\frac23\mathbf p_3$.
For even $m\ge4$, apply the positive linear operator
$\Sigma(\mathbf p_{m-2},\cdot)$ to this inequality.
Since $\mathbf p_{m-2}$ has even parity, this operator sends
$\mathbf p_s$ to $\mathbf p_{m-2}\star\mathbf p_s
=\mathbf p_{m-2+s}$.
Together with the case $m=2$, this gives
\begin{equation}\label{eq:kfour-even-to-odd}
 2\mathbf p_m\le
 \frac13\mathbf p_{m-1}+\frac23\mathbf p_{m+1}
 \qquad(m\ge2\text{ even}).
\end{equation}
The right-hand side is a convex combination of two odd path
generators. Since $\mathcal K_1$ is downward closed, it follows
that $2\mathbf p_m\in\mathcal K_1$ for every even $m\ge2$.
This proves $2\mathcal K_0\subseteq\mathcal K_1$.

For the second inclusion, $\mathbf p_1/3=\mathbf a$.
If $m\ge3$ is odd, the profiles $\mathbf p_m$ and
$\mathbf p_{m-1}$ have the same normalizing denominator, and
\begin{equation}\label{eq:kfour-odd-to-even}
 \frac13\mathbf p_m\le\frac b2\mathbf p_{m-1}.
\end{equation}
Indeed, since $m$ is odd, the path-profile formula gives
\[
 \frac13\mathbf p_m
 =\frac{1}{6^{(m-1)/2}}
   \left(\frac{b^m}{3},\frac{mzb^{m-1}}{3}\right),
 \qquad
 \frac b2\mathbf p_{m-1}
 =\frac{1}{6^{(m-1)/2}}
   \left(\frac{b^m}{2},\frac{(m-1)zb^{m-1}}{2}\right).
\]
Since $b^m$ and $zb^{m-1}$ have nonnegative coefficients,
the coordinatewise comparisons reduce to
\[
 \frac13\le\frac12,\qquad
 \frac m3\le\frac{m-1}{2}.
\]
The second inequality is equivalent to $m\ge3$.
The polynomial $b/2$ has nonnegative coefficients summing to one,
so Lemma~\ref{lem:kfour-basic-closure} gives
$\mathbf p_m/3\in\mathcal K_0$.
Together with the case of $\mathcal E_1$, this proves
$\mathcal K_1/3\subseteq\mathcal K_0$.
\end{proof}

\begin{lemma}\label{lem:kfour-series}
If $U\in\mathcal K_p$ and $V\in\mathcal K_q$, then
$U\star V\in\mathcal K_{(p+q)\bmod2}$.
\end{lemma}

\begin{proof}
By positivity, bilinearity, and compatibility with translations,
together with the convexity of the comparison classes and
Lemma~\ref{lem:kfour-basic-closure} (i), (ii), it suffices to prove
the assertion for pairs of generators.
We first treat
profiles with zero second coordinate.
If $(h,0)\in\mathcal E_0$, then
\[
 (h,0)\star U=h(z)U\in\mathcal K_p,
\]
since $\lVert h\rVert_1\le1$.
If $(h,0)\in\mathcal E_1$, then
\[
 (h,0)\star U=
 \begin{cases}
  \dfrac h2(2U),&U\in\mathcal K_0,\\[4pt]
  \dfrac h2(U/3),&U\in\mathcal K_1.
 \end{cases}
\]
Here $\lVert h\rVert_1/2\le1$, so Lemmas~\ref{lem:kfour-basic-closure}
and~\ref{lem:kfour-parity} give membership in $\mathcal K_1$
and $\mathcal K_0$, respectively.

Next consider multiplication by $\mathbf p_1$.
We have $\mathbf p_1\star\mathbf p_m=\mathbf p_{m+1}$ for all
$m\ge1$, and
\[
 \mathbf p_1\star\mathbf a=2\mathbf p_2\in\mathcal K_1.
\]
Its products with members of $\mathcal E_0$ and $\mathcal E_1$
were treated above. Thus
$\mathbf p_1\star\mathcal K_p\subseteq\mathcal K_{(p+1)\bmod2}$.
Associativity and $\mathbf p_m=\mathbf p_1^{\star m}$ now give
closure under multiplication by every path generator.

Finally,
\[
 \mathbf a\star U=
 \begin{cases}
  \dfrac13(\mathbf p_1\star U),&U\in\mathcal K_0,\\[4pt]
  2(\mathbf p_1\star U),&U\in\mathcal K_1.
 \end{cases}
\]
In the first case $\mathbf p_1\star U\in\mathcal K_1$;
in the second it belongs to $\mathcal K_0$.
Lemma~\ref{lem:kfour-parity} therefore gives the required output
class in both cases. This completes the proof.
\end{proof}

\subsection{Parallel closure}

We use the coefficient bound~\eqref{eq:kfour-pointwise} and
Vandermonde's identity to treat all path lengths at once.
Binomial coefficients are understood to be zero when their lower
index is outside the interval from zero to their upper index.

\begin{lemma}\label{lem:kfour-parallel}
If $U\in\mathcal K_p$ and $V\in\mathcal K_q$, then
$U\diamond V\in\mathcal K_{(p+q-1)\bmod2}$.
\end{lemma}

\begin{proof}
By~\eqref{eq:kfour-hull}, choose dominating expressions
\[
 U\le\sum_i\lambda_i z^{h_i}G_i,\qquad
 V\le\sum_j\mu_j z^{k_j}H_j,
\]
where $G_i\in\mathcal G_p$, $H_j\in\mathcal G_q$, and
$\sum_i\lambda_i\le1$, $\sum_j\mu_j\le1$.
Positivity and bilinearity give
\[
U\diamond V
 \le\sum_{i,j}\lambda_i\mu_j
       \bigl((z^{h_i}G_i)\diamond(z^{k_j}H_j)\bigr)
 =\sum_{i,j}\lambda_i\mu_j z^{h_i}
       \bigl(G_i\diamond z^{k_j-h_i}H_j\bigr).
\]
Since the product weights have total at most one, it suffices to
prove the assertion for two generators with an arbitrary relative
integer translation.

Put $\varepsilon=(p+q-1)\bmod2$, and let $\kappa=6$ if $p=q=0$
and $\kappa=1$ otherwise. For $U=(c_U,s_U)$,
$V=(c_V,s_V)$, write $U\diamond V=(c',s')$.
The parallel formula gives
\[
 c'+s'=\kappa(c_U+s_U)\odot(c_V+s_V).
\]
Consequently,
\begin{equation}\label{eq:kfour-parallel-coefficient}
 \max_i\bigl(c'(i)+s'(i)\bigr)
 \le\kappa A_pA_q\le A_\varepsilon.
\end{equation}
The last comparison is $2/3\le1$ for $p=q=0$,
$1/3\le1/3$ for $p\ne q$, and $1\le1$ for $p=q=1$.

\smallskip
\noindent
\underline{\emph{Products with $(h,0)$.}}
Suppose that $U=(h,0)\in\mathcal E_p$; a translate of a member of
$\mathcal E_p$ still belongs to $\mathcal E_p$.
Then $s'=0$ and
\[
 \lVert c'\rVert_1\le\kappa \lVert h\rVert_1\max_i\bigl(c_V(i)+s_V(i)\bigr)
 \le\kappa (p+1) A_q.
\]
The last quantity equals $2$ if $p=q$, $1$ if $(p,q)=(0,1)$,
and $2/3$ if $(p,q)=(1,0)$.
It is therefore at most $\varepsilon+1$ in all cases.
Together with~\eqref{eq:kfour-parallel-coefficient}, this gives
$(c',0)\in\mathcal E_\varepsilon$.

\smallskip
\noindent
\underline{\emph{Products of two path generators.}}
Consider $\mathbf p_m\diamond z^h\mathbf p_n$ for any $m,n\ge1$
and $h\in\mathbb Z$.
Here $p=m\bmod2$ and $q=n\bmod2$.
Write $\mathbf p_m=(c_m,s_m)$ and
$z^h\mathbf p_n=(\widetilde c_n,\widetilde s_n)$.

If $h$ is even, the disjoint parity supports give
\[
 \mathbf p_m\diamond z^h\mathbf p_n
 =\kappa\bigl(c_m\odot\widetilde c_n,
              s_m\odot\widetilde s_n\bigr)
 \le
 \begin{cases}
  \mathbf p_m,&n\text{ odd},\\
  z^h\mathbf p_n,&m\text{ odd},\ n\text{ even},\\
  2\mathbf p_m,&m,n\text{ even}.
 \end{cases}
\]
Indeed, the coefficients of either coordinate of an odd path
profile are at most $1$, while those of an even path profile are
at most $1/3$, by~\eqref{eq:kfour-pointwise}.
In the first two cases $\kappa=1$ and the dominating profile has
the output parity. In the last case $\kappa=6$ and
$2\mathbf p_m\in\mathcal K_1$ by Lemma~\ref{lem:kfour-parity}.

Now suppose that $h$ is odd. Then
$c_m\odot\widetilde c_n=s_m\odot\widetilde s_n=0$, so the product
has the form $(\kappa D_{mn,h},0)$, where
\[
 D_{mn,h}=c_m\odot(z^hs_n)+s_m\odot(z^hc_n).
\]
Its largest coefficient satisfies the required bound
by~\eqref{eq:kfour-parallel-coefficient}.
To estimate its coefficient sum, put $M=m+n$ and $k=(h+1)/2$.
Vandermonde's identity gives
\begin{align*}
 \sum_i\binom mi\binom{n-1}{i-k}
 &=\binom{M-1}{m-k},\\
 \sum_i\binom{m-1}{i}\binom n{i-k+1}
 &=\binom{M-1}{m-k}.
\end{align*}
The coefficient sums of the two terms defining $D_{mn,h}$ are,
respectively, $n$ times the first sum and $m$ times the second sum,
divided by $6^{\lfloor m/2\rfloor+\lfloor n/2\rfloor}$.
Since
\[
 \frac{\kappa}{6^{\lfloor m/2\rfloor+\lfloor n/2\rfloor}}
 =\frac1{6^{\lfloor(M-1)/2\rfloor}},
\]
we obtain
\begin{equation}\label{eq:kfour-vandermonde}
 \kappa \lVert D_{mn,h}\rVert_1
 =\frac{M}{6^{\lfloor(M-1)/2\rfloor}}
   \binom{M-1}{m-(h+1)/2}
 \le\frac{T_M}{6^{\lfloor(M-1)/2\rfloor}}
 \le \varepsilon+1.
\end{equation}
The first inequality bounds a binomial coefficient by a central
one. The second is Lemma~\ref{lem:kfour-binomial}, since
$\varepsilon=(M-1)\bmod2$.
Thus $(\kappa D_{mn,h},0)\in\mathcal E_\varepsilon$.
This proves the assertion for all pairs of path generators.

\smallskip
\noindent
\underline{\emph{Products involving $\mathbf a$.}}
For $V=z^h\mathbf p_m$, the normalization factors give
\[
 \mathbf a\diamond V=
 \begin{cases}
  2(\mathbf p_1\diamond V),&m\text{ even},\\[4pt]
  \dfrac13(\mathbf p_1\diamond V),&m\text{ odd}.
 \end{cases}
\]
The path case and Lemma~\ref{lem:kfour-parity} put these products
in $\mathcal K_1$ and $\mathcal K_0$, respectively.
Products of $\mathbf a$ with profiles in $\mathcal E_p$ were
treated in the first part.
Finally, since $\mathbf a$ has parity $0$ and $\mathbf p_1$
has parity $1$, we have
\[
 \mathbf a\diamond z^h\mathbf a
 =6 \cdot \Pi\left(\frac{\mathbf p_1}{3},
             \frac{z^h\mathbf p_1}{3}\right)
 =\frac23\bigl(\mathbf p_1\diamond z^h\mathbf p_1\bigr)
 \in\mathcal K_1.
\]
Here the last inclusion follows from the path case and
Lemma~\ref{lem:kfour-basic-closure} (i).
This completes the proof.
\end{proof}

\begin{proposition}\label{prop:kfour-ttsp-bound}
Let $H$ be a two-terminal series-parallel graph, and let
$d_H=|V(H)|-1$. Then
$\widehat U_H\in\mathcal K_{d_H\bmod2}$.
In particular,
$F(H)\le B_{d_H}$.
\end{proposition}

\begin{proof}
For a single edge, the normalized profile is
$z^{-1} \mathbf p_1 \in\mathcal K_1$.
Lemmas~\ref{lem:kfour-normalized-composition}, \ref{lem:kfour-series},
and~\ref{lem:kfour-parallel}, together with induction on a
series-parallel construction, give the asserted inclusion.
The bound $F(H)\le B_{d_H}$ now follows from
Lemma~\ref{lem:Kp-mass-bound}.
\end{proof}

Every $2$-connected $K_4$-minor-free graph admits terminals for
which it is two-terminal series-parallel.
For the equivalent characterization by series-parallel blocks, see
\cite{CLP2017}.

\begin{lemma}\label{lem:kfour-odd-equality}
Let $H$ be a $2$-connected $K_4$-minor-free graph of odd order.
Then $F(H)=B_{|V(H)|-1}$ if and only if $H\cong K_3$.
\end{lemma}

\begin{proof}
The if direction follows from $F(K_3)=6=B_2$.
Suppose that $|V(H)|=2k+3$ and $F(H)=6^{k+1}$.
Since $H$ is $K_4$-minor-free, it has a vertex $v$
of degree at most two;
see \cite[Sections~11.1--11.2]{BrandstadtLeSpinrad1999}.
Since $H$ is $2$-connected, $v$ has degree two.
Write $N_H(v)=\{x,y\}$, put $e=vx$, and let $J=H-v$.

By \cite[Lemma~9]{Eppstein1992}, $H$ is two-terminal series-parallel
with terminals $v,x$. 
Since $d_H=2k+2$, Proposition~\ref{prop:kfour-ttsp-bound} gives
\[
 \widehat U_H
 =\frac{(C_H,S_H)}{6^{k+1}}\in\mathcal K_0.
\]
Since $e=vx$ is an edge, $C_H(t)=0$ for $|t|>1$.
By Lemma~\ref{lem:Kp-mass-bound}, for each $t \in \{-1,0,1\}$,
\[
6^{-(k+1)}\bigl(C_H(t)+S_H(t)\bigr)
\le \frac13,
\]
and hence
\[
C_H(t)+S_H(t)\le 2\cdot 6^k.
\]
Consequently,
\[
6^{k+1}
  =F(H)=\sum_{t=-1}^{1}C_H(t)
  \le\sum_{t=-1}^{1}
       \bigl(C_H(t)+S_H(t)\bigr)
  \le 3\cdot 2\cdot 6^k
   =6^{k+1}.
\]
Thus equality holds throughout, and hence
\[
C_H(0)=2\cdot 6^k,
\qquad S_H(0)=0.
\]

We claim that $J$ has no even-length $x$--$y$ path.
Suppose that such a path exists. Extend it to a spanning tree of
the connected graph $J$, and color this tree alternately with
$0$ and $1$, with $f(x)=0$. Then $f(y)=0$.
The labeling is $1$-Lipschitz on $J$, since it is binary, and its
tight graph contains the spanning tree.
Extend $f$ to $H$ by setting $f(v)=0$.
Both edges incident with $v$ are then nontight, while the tight
graph on $J$ is connected. Hence this labeling is counted by
$S_e(H)$, a contradiction.

It follows that $J$ is bipartite. Indeed, if $J$ contained an odd
cycle $D$, the $2$-connectivity of $H$ and Menger's theorem would
give two $v$--$D$
paths meeting only at $v$ and having distinct endpoints on $D$;
take their first intersections with $D$.
Since $v$ has degree two, these paths start with $vx$ and $vy$.
After deleting $v$, their union with either of the two arcs of
$D$ gives an $x$--$y$ path in $J$.
The two arcs have opposite parities, so one of these paths has
even length, contrary to the claim.
In Figure~\ref{fig:bb-odd-cycle-parity}, $r,s$ are the first
intersections with $D$, $P_x,P_y$ are the remaining portions of
the two paths after deleting $v$, and $D_1,D_2$ are the two
$r$--$s$ arcs of $D$. Internal vertices are suppressed.
\input{fig_odd_cycle_parity}

Finally, let $f$ be a facet labeling of $H$ constant on $e$.
Since the tight graph is connected and $vx$ is nontight, the
edge $vy$ is tight, and $v$ is a leaf of the tight graph.
Deleting $v$ therefore gives a facet labeling of $J$.
Restriction is injective on these labeling classes, since
$f(v)=f(x)$. Proposition~\ref{prop:bipartite-known} now yields
\[
 2\cdot6^k=E_e(H)\le F(J)
 \le2^{|V(J)|-1}=2\cdot4^k.
\]
Hence $k=0$, and consequently $H\cong K_3$.
\end{proof}

\subsection{Proofs of the upper bounds}

\begin{proof}[Proof of Theorem~\ref{thm:kfour-main}]
Let $H_1,\ldots,H_r$ be the blocks of $G$, let
$d_i=|V(H_i)|-1$, and let $o$ be the number of odd $d_i$.
Since each block $H_i$ is either a single edge or a $2$-connected
$K_4$-minor-free graph, we have $F(H_i) \le B_{d_i}$
by Proposition~\ref{prop:kfour-ttsp-bound}.
Since $\sum_i d_i=n-1$, the definition of $B_d$ gives
\[
 \prod_{i=1}^r B_{d_i}
 =\left(\frac23\right)^{\lfloor o/2\rfloor}B_{n-1}.
\]
Proposition~\ref{lem:onesum} therefore yields
\[
 F(G)=\prod_{i=1}^r F(H_i)
 \le\left(\frac23\right)^{\lfloor o/2\rfloor}B_{n-1}
 \le B_{n-1}.
\]
The stated $1$-sums attain the bound by
Proposition~\ref{lem:onesum}, the equalities
$F(K_3)=6$ and $F(K_2)=2$, and the definition of $B_d$.

Suppose now that $n$ is odd and equality holds. Then $o$ is even,
so the displayed inequalities force $o=0$ and
$F(H_i)=B_{d_i}$ for every $i$. Thus every block is $2$-connected
of odd order, and Lemma~\ref{lem:kfour-odd-equality} gives
$H_i\cong K_3$.
\end{proof}

\begin{proof}[Proof of the upper-bound part of Theorem~\ref{thm:intro-main}]
Let \(H_1,\ldots,H_r\) be the blocks of \(G\), and put $d_i=|V(H_i)|-1$.
Then $\sum_{i=1}^r d_i=n-1$.
By assumption, each \(H_i\) is either long-hole-free or \(K_4\)-minor-free. Hence Theorem~\ref{thm:lhf-upper-equality} and Theorem~\ref{thm:kfour-main} give
$F(H_i)\le W_{d_i}$
for every \(i\). By Proposition~\ref{lem:onesum} and Lemma~\ref{lem:Wsuper},
\[
 F(G)
 =\prod_{i=1}^r F(H_i)
 \le \prod_{i=1}^r W_{d_i}
 \le W_{\sum_i d_i}
 =W_{n-1}.
\]

It remains to determine the equality cases. 
Suppose that
$F(G)=W_{n-1}$.
Then equality holds in both inequalities above. In particular, $F(H_i)=W_{d_i}$
for every \(i\).

Each block $H_i$ is either isomorphic to $K_2$
or $2$-connected.
Suppose that $H_i$ is \(2\)-connected.
If \(H_i\) is long-hole-free, Theorem~\ref{thm:lhf-upper-equality} shows that
it is isomorphic to \(K_3\) or \(K_4\).
Suppose that \(H_i\) is \(K_4\)-minor-free.
If \(d_i\) is odd and \(d_i\ge3\), Theorem~\ref{thm:kfour-main} gives
\[
 F(H_i)\le B_{d_i}<W_{d_i},
\]
a contradiction. 
Hence \(d_i\) is even.
Then \(B_{d_i}=W_{d_i}\), and Lemma~\ref{lem:kfour-odd-equality} gives \(H_i\cong K_3\). Thus every block $H_i$ of \(G\) is \(K_2\), \(K_3\), or \(K_4\).

Finally, the equality conditions in Lemma~\ref{lem:Wsuper} show that a \(K_2\) block cannot occur together with another block, and that at most one block can be a \(K_4\). Hence \(G\) is \(K_2\), a \(1\)-sum of triangles, or a \(1\)-sum of one copy of \(K_4\) and zero or more triangles.

Conversely, Proposition~\ref{prop:attainment} shows that
all these graphs attain equality.
\end{proof}

%% file: fig_odd_cycle_parity.tex
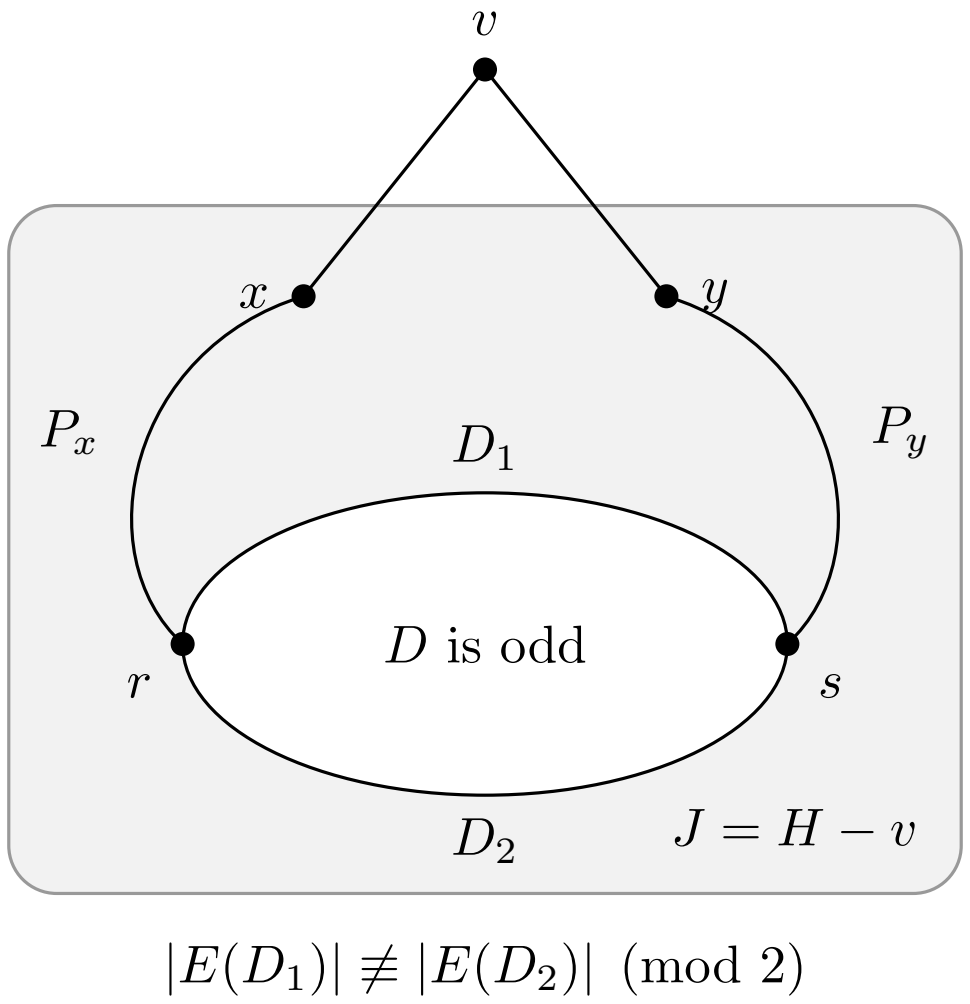
\begin{figure}[htbp]
\centering
\begin{tikzpicture}[x=1cm,y=1cm,font=\small,
  bbvertex/.style={circle,fill=black,inner sep=1.6pt},
  every path/.style={line width=.6pt}]
  \filldraw[fill=black!5,draw=black!40,rounded corners=9pt]
    (-3.15,-1.95) rectangle (3.15,2.6);
  \node[anchor=south east] at (3,-1.8) {$J=H-v$};
  \fill[white] (0,-.3) ellipse [x radius=2,y radius=1];
  \draw (2,-.3) arc[start angle=0,end angle=180,
    x radius=2,y radius=1];
  \draw (-2,-.3) arc[start angle=180,end angle=360,
    x radius=2,y radius=1];

  \coordinate (v) at (0,3.5);
  \coordinate (x) at (-1.2,2);
  \coordinate (y) at (1.2,2);
  \coordinate (r) at (-2,-.3);
  \coordinate (s) at (2,-.3);
  \draw (v)--(x);
  \draw (v)--(y);
  \draw (x) .. controls (-2.35,1.65) and (-2.65,.3) .. (r);
  \draw (y) .. controls (2.35,1.65) and (2.65,.3) .. (s);
  \node[bbvertex,label=above:$v$] at (v) {};
  \node[bbvertex,label=left:$x$] at (x) {};
  \node[bbvertex,label=right:$y$] at (y) {};
  \node[bbvertex,label=below left:$r$] at (r) {};
  \node[bbvertex,label=below right:$s$] at (s) {};
  \node at (-2.75,1.1) {$P_x$};
  \node at (2.75,1.1) {$P_y$};
  \node at (0,1.0) {$D_1$};
  \node at (0,-1.6) {$D_2$};
  \node at (0,-.3) {$D$ is odd};
  \node at (0,-2.45)
    {$|E(D_1)|\not\equiv |E(D_2)|\pmod 2$};
\end{tikzpicture}
\caption{Two $x$--$y$ paths of opposite parity from an odd cycle.}
\label{fig:bb-odd-cycle-parity}
\end{figure}

%% file: lastcommentsection_revised.tex
\section{Further consequences and remarks}\label{last_sec}

We conclude with two kinds of consequences of our results. First,
we obtain the upper bound for additional graph classes, using both
forbidden-minor structure and a vertex-completion argument. 
Second, we return to the connected-partition fiber method
from Section~\ref{sec:fibers}: we give a uniform bound for fibers over
long-hole-free graphs and explain why extending this bound
to arbitrary bipartite host graphs would already resolve
the general Braun--Bruegge upper-bound conjecture.

\subsection{Further graph classes satisfying the upper bound}

We first apply the blockwise upper bound to a class defined by an
excluded minor.

Let \(K_4^\dagger\) denote the graph obtained from \(K_4\) by
subdividing one edge once.

\begin{corollary}
The Braun--Bruegge upper bound holds for every connected
\(K_4^\dagger\)-minor-free graph. In particular, it holds for every connected
\(K_{2,3}\)-minor-free graph.
\end{corollary}

\begin{proof}
By \cite[Lemma~3.1]{HetheringtonWoodall}, every block of a
$K_4^\dagger$-minor-free graph is either $K_4$-minor-free
or isomorphic to $K_4$.
Since $K_4$ is long-hole-free,
Theorem~\ref{thm:intro-main} gives the first assertion.

The second assertion follows because $K_{2,3}$ is a minor
of $K_4^\dagger$, so every $K_{2,3}$-minor-free graph is
$K_4^\dagger$-minor-free.
\end{proof}

We next obtain an upper bound by a different method,
based on making a vertex universal, that is, adjacent
to every other vertex. Unlike the preceding
minor-exclusion argument, this approach imposes a
local condition on a single vertex and does not
require long-hole-freeness.

Let $N_G[v]$ denote the closed neighborhood of $v$.
Then a vertex $v$ is said to be
\textit{co-simplicial} if
$V(G)\setminus N_G[v]$ is independent.

\begin{proposition}
\label{prop:cosimplicial-completion}
Let $G$ be connected and let $v\in V(G)$ be co-simplicial. 
Let $R:=V(G)\setminus N_G[v]$ and
$J:=G+\{vw:w\in R\}$.
Thus $v$ is universal in $J$. Then
$F(G)\le F(J)$.
\end{proposition}

\begin{proof}
Normalize every facet labeling $f$ of $G$ by $f(v)=0$.
For every $x\in V(G)\setminus(R\cup\{v\})$,
we have $vx\in E(G)$, and hence
$f(x)\in\{-1,0,1\}$.
Since $R$ is independent, every neighbor of a vertex $w\in R$
lies outside $R$. As $G$ is connected, every $w\in R$ has a
neighbor, and therefore $f(w)\in\{-2,-1,0,1,2\}$.

Define a labeling $g$ of $J$ by
$g(x)=f(x)$ for $x\notin R$,
and, for $w\in R$,
\[
 g(w)=
 \begin{cases}
  -1,& f(w)=-2,\\
  f(w),& -1\le f(w)\le1,\\
  1,& f(w)=2.
 \end{cases}
\]
Thus $g(w)$ is obtained by clipping $f(w)$ to the interval
$[-1,1]$.

We first check that $g$ is $1$-Lipschitz on $J$.
The new edges $vw$, $w\in R$, clearly satisfy
$|g(v)-g(w)|\le1$.
Now let $wz\in E(G)$ with $w\in R$. Then $z\notin R$.
If $f(w)=2$, the $1$-Lipschitz condition forces $f(z)=1$,
and hence $g(w)=g(z)=1$.
The case $f(w)=-2$ is symmetric, while all other old edge
inequalities are unchanged. Hence $g$ is $1$-Lipschitz.

We next show that $\T_g$ is connected. 
Suppose that $f(w)=2$, and let $z$ be a neighbor of $w$.
Since $z\notin R\cup\{v\}$, we have $vz\in E(G)$, and hence
$f(z)\in\{-1,0,1\}$. Together with $|f(w)-f(z)|\le1$, this gives
$f(z)=1$.
The old tight
edges $wz$ disappear after clipping, but the new edge $wv$ is
tight. Moreover, every such $z$ is adjacent to $v$ and satisfies
$g(z)=1$, so $vz$ is also tight. Thus every old tight edge $wz$
is replaced by the tight path $w-v-z$.
The case $f(w)=-2$ is symmetric, and all other old tight edges
remain tight. Since $\T_f$ is connected, so is $\T_g$.
Therefore $g$ is a facet labeling of $J$.

It remains to show that the map $f\mapsto g$ is injective.
The values of $f$ outside $R$ are unchanged. For $w\in R$,
if $g(w)=0$, then $f(w)=0$. If $g(w)=1$, then
$f(w)\in\{1,2\}$, and
$f(w)=1$ if and only if $w$ has a neighbor $z$ in $G$
with $g(z)=0$.
Indeed, if $f(w)=2$, then every neighbor of $w$ has value $1$.
Conversely, if $f(w)=1$ and no neighbor has value $0$, then all
neighbors of $w$ have value $1$, so $w$ is isolated in $\T_f$,
a contradiction. The case $g(w)=-1$ is symmetric.
Thus $f$ is uniquely determined by $g$, proving the injectivity
and hence
$F(G)\le F(J)$.
\end{proof}

\begin{theorem}
\label{thm:cosimplicial-BB}
Let $G$ be a connected graph on $n\ge2$ vertices.
If $G$ has a co-simplicial vertex, then
$F(G)\le W_{n-1}$.
\end{theorem}

\begin{proof}
The case $n=2$ is immediate. Suppose $n\ge3$, let $v$ be a
co-simplicial vertex, and let $J$ be the graph in
Proposition~\ref{prop:cosimplicial-completion}. 
Since $v$ is universal in $J$, the graph $J$ is
the join of $K_1$ and $J-v$, obtained by adding
all edges between their vertex sets.
Hence the
Braun--Bruegge upper bound for join graphs
\cite[Theorem~1.4]{MoriMoriOhsugi2025}, together with
Proposition~\ref{prop:cosimplicial-completion}, gives
$F(G)\le F(J)\le W_{n-1}$.
\end{proof}

Write $\Delta(G)$ for the maximum degree of $G$.

\begin{corollary}
The Braun--Bruegge upper bound holds for every connected graph
$G$ on at least two vertices satisfying
$\Delta(G)\ge |V(G)|-2$.
\end{corollary}

\begin{proof}
A vertex of degree at least $|V(G)|-2$ has at most one nonneighbor
and is therefore co-simplicial. Apply
Theorem~\ref{thm:cosimplicial-BB}.
\end{proof}

\subsection{Fiber bounds and their limitations}

The connected-partition fiber estimate developed in Section~\ref{sec:fibers}
plays a central role in the proof of the long-hole-free upper
bound. Combined with Theorem~\ref{thm:lhf-upper-equality}, it
gives an unconditional uniform bound for fibers over long-hole-free
graphs, with the number of parts replacing the number of vertices.

\begin{corollary} \label{cor:lhf-uniform-local}
For every connected long-hole-free graph $H$, every fiber
\eqref{eq:lhf-cpf} on $p$ connected parts satisfies
$f_0(\mathcal A(H,\mathcal B,\phi))\le W_{p-1}$.
In particular, for every edge $e$ of $H$,
${P_e(H)\le W_{|V(H)|-2}.}$
\end{corollary}

\begin{proof}
Apply Lemma~\ref{lem:lhf-proper-fiber} with $N=p+1$; its smaller-order
hypothesis is supplied by Theorem~\ref{thm:lhf-upper-equality}. For the
local assertion apply Corollary~\ref{cor:lhf-local-inductive}
with $N=|V(H)|$.
\end{proof}

The preceding fiber estimate applies to long-hole-free host graphs.
One may ask whether a comparable bound remains valid for a wider
class of host graphs. The next proposition shows that even the case of zero prescribed labelings for arbitrary bipartite host graphs is equivalent
to the Braun--Bruegge upper bound in full generality.

\begin{proposition}
\label{prop:bipartite-fiber-obstruction}
The following are equivalent:
\begin{enumerate}[label={\rm (\roman*)}]
\item
The Braun--Bruegge upper bound $F(G)\le W_{|V(G)|-1}$
holds for every connected graph $G$.

\item
For every connected bipartite graph $H$ and every connected
partition $\mathcal B=(B_1,\ldots,B_p)$
of $V(H)$, $f_0\bigl(\mathcal A(H,\mathcal B,0)\bigr)\le W_{p-1}$,
where $0$ means that the prescribed labeling
$\phi_i$ is identically zero on each part $B_i$.
\end{enumerate}
\end{proposition}

\begin{proof}
Let $H$ be connected, and let $\mathcal B=(B_1,\ldots,B_p)$
be a connected partition with quotient graph $Q$.
When all prescribed labelings are zero, the offset constraints
are $|a_j-a_i|\le1$ for $ij\in E(Q)$.
Thus Lemma~\ref{lem:fiber-offset-merging} (i) gives
\[
\mathcal A(H,\mathcal B,0)\cong\Lip(Q)
\]
affinely, and hence
\[
f_0\bigl(\mathcal A(H,\mathcal B,0)\bigr)=F(Q).
\]
Since $Q$ is connected and has $p$ vertices,
{\rm (i)} immediately implies {\rm (ii)}.

Conversely, suppose that {\rm (ii)} holds, and let $X$
be an arbitrary connected graph.
Subdivide every edge $uv$ of $X$ once, introducing a vertex
$s_{uv}$, and denote the resulting bipartite graph by $H$.

Assign each subdivision vertex \(s_{uv}\) to either \(u\) or \(v\).
For each $u\in V(X)$, let $B_u$ consist of $u$ and the
subdivision vertices assigned to it.
These sets form a connected partition $\mathcal B$ of $V(H)$:
each $H[B_u]$ is a star, possibly consisting of a single vertex.
The quotient graph is naturally isomorphic to $X$.

Applying the identity above and {\rm (ii)}, we obtain
\[
F(X)
=
f_0\bigl(\mathcal A(H,\mathcal B,0)\bigr)
\le W_{|V(X)|-1},
\]
since $\mathcal B$ has $|V(X)|$ parts.
Thus {\rm (i)} holds.
\end{proof}

\begin{remark}
The equivalence in
Proposition~\ref{prop:bipartite-fiber-obstruction}
remains valid if condition {\rm (ii)} is required only
for partitions whose parts induce stars, possibly
consisting of a single vertex.
\end{remark}